\documentclass[pdflatex,sn-mathphys-num]{sn-jnl}
\usepackage{amsfonts,amssymb,mathtools}
\usepackage{enumitem,microtype}
\usepackage[nameinlink,capitalise,noabbrev]{cleveref}
\allowdisplaybreaks
\theoremstyle{thmstyleone}
\newtheorem{theorem}{Theorem}[section]
\newtheorem{lemma}[theorem]{Lemma}
\newtheorem{proposition}[theorem]{Proposition}

\theoremstyle{thmstylethree}

\newtheorem{example}[theorem]{Example}
\theoremstyle{thmstyletwo}
\newtheorem{remark}[theorem]{Remark}
\crefname{assumption}{Assumption}{Assumptions}
\crefname{example}{Example}{Examples}
\newcommand{\E}{\mathbb E}
\newcommand{\Pp}{\mathbb P}
\newcommand{\Prob}{\mathbb P}
\newcommand{\Hd}{\mathbb H_d}
\newcommand{\one}{\mathbf 1}

\DeclareMathOperator{\tr}{Tr}
\DeclareMathOperator{\diag}{diag}
\newcommand{\TV}{\mathrm{TV}}
\newcommand{\HS}{\mathrm{HS}}
\newcommand{\eff}{\mathrm r}

\newcommand{\cF}{\mathcal F}

\hypersetup{pdftitle={Maximal Matrix Rosenthal Inequalities and Block Contraction for Markov Chains},
  pdfauthor={Yanjin Xiang and Zhihua Zhang}}
\begin{document}

\title[Maximal inequalities and block contraction]{Maximal Matrix Rosenthal Inequalities and Block Contraction for Markov Chains}
\author[1]{\fnm{Yanjin} \sur{Xiang}}\email{yjxiang@stu.pku.edu.cn}
\author[1]{\fnm{Zhihua} \sur{Zhang}}\email{zhzhang@math.pku.edu.cn}
\affil[1]{\orgdiv{School of Mathematical Sciences}, \orgname{Peking University}, \orgaddress{\city{Beijing}, \country{China}}}

\abstract{Successive observations of a Markov chain can cancel, leaving a small terminal variance even when earlier partial sums are large. We consider bounded Hermitian observations, each centered under its own marginal law, and allow the transition kernel to change with time. Let $V$ be the second moment matrix of the terminal sum. When $V$ is nonzero with effective rank $r$, put $q=\max\{p,\log(e r)\}$. Suppose the centered one-step $L^2$ norms have product at most $e^{-1}$ between successive checkpoints, except on the last interval. The running maximum of the partial-sum norms has $L^p$ norm at most $C(\sqrt{q\|V\|}+qW)$, where $W$ is the largest sum of observation envelopes on one interval. Scalar and diagonal examples attain the two scales in $qW$. If only the centered norms of the product kernels decay exponentially, the answer changes even for scalar observations bounded by one. Let $A$ be the sum of their marginal second moments. With bounded terminal variance and $p$ comparable to $\log(e+A)$, the worst-case order is $p^2/\log p$. Stationary finite-state chains with a common mixing scale attain it at the terminal time. Under forward mixing in total variation we also give a matrix bound in terms of local conditional variances.}
\maketitle

\section{Introduction}\label{sec:intro}

Suppose a Markov chain stays in the same state for two steps. If we observe the same matrix at both steps and give it opposite signs, the two observations cancel. Stop after the first step, though, and we see the whole matrix. This simple example raises a question about partial sums $S_m=\sum_{k<m}F_k(X_k)$ of centered Hermitian observations. The terminal second moment $V_n=\E S_n^2$ takes cancellation across times into account. Can we use it to bound the largest partial sum as well? If so, how much must we allow for what happens between cancellations?

Write $Z_n=\max_{m\le n}\|S_m\|$. For $V_n\ne0$ and $p\ge2$, let
\[
 r_n=\frac{\tr V_n}{\|V_n\|},\qquad q=p\vee\log(e r_n).
\]
Mark deterministic checkpoints along the chain. Assume that on each interval except the last, the centered one-step transition norms $\sigma_k$ have product at most $e^{-1}$. Let $W$ be the largest sum of observation envelopes on any one interval. Then
\[
 \|Z_n\|_{L^p}\le C\bigl(\sqrt{q\|V_n\|}+qW\bigr)
 \qquad\text{(\cref{l2q:thm:main}).}
\]
Both scales in $qW$ occur on two-state chains. Scalar observations give a lower bound of order $pW$. With a suitable schedule of diagonal observations, the lower bound is of order $W\log(e r_n)$ even at $p=2$ (\cref{chk:rmk:necessity}). In both examples the square-root term is smaller in order.

Now suppose we know only that the kernel over a whole block contracts. Each one-step norm in that block could still equal one. How large can $Z_n$ be in this case? Take scalar observations bounded by one and write $A=\sum_{k<n}\E F_k(X_k)^2$ and $\lambda_F=\log(e+A)$. If the centered norms of the product kernels decay exponentially and the terminal variance stays bounded, we get $\|Z_n\|_{L^p}\le C p(p+\lambda_F)/\log(e+p)$. When $p\asymp\lambda_F\to\infty$, the order $p^2/\log p$ is sharp. A family of stationary finite-state chains attains it already at the terminal time. The mixing scale is the same throughout the family, since the $65$-step kernel of every chain has centered norm below $e^{-1}$. Along the chosen horizons $V_n$ tends to $17/36$ (\cref{thm:scalar-product}).

The proofs start by asking how much of the remaining sum one can predict from the current state. This conditional mean is the backward potential. Adding it to the sum so far gives a martingale whose mean quadratic variation is bounded by $V_n$. For the matrix bound we choose a cut in each nonfinal checkpoint interval, giving index $k$ weight $1-\sigma_k^2$. Fix the path and average the block sums over these cuts. The resulting blocks add up to $S_n$, and the sum of their second moments is bounded by a constant times $V_n$ in Loewner order. A matrix exponential estimate on separated blocks then gives the linear remainder. If only the product kernels contract, every cut weight may be zero. For scalar observations we can instead truncate the backward potentials and group the blocks by parity. A gap of length proportional to $\log p$ lets us take the exponential parameter of order $(\log p)/(p+\lambda_F)$. For the matching example we use a birth--death chain that occasionally jumps from its top state straight back to zero, and observe its increments along edges.

Under forward mixing in total variation we can use the conditional squares of the martingale increments to measure what happens inside a mixing interval. This gives a remainder $Cqh$ that reflects cancellation on that interval (\cref{thm:conditional-energy}). The following examples show how the choice of variance and envelope affects the bound.

\subsection{Geometry and temporal cancellation}
First consider independent sign vectors observed in two alternating bases (\cref{row:ex:harmonic}). The $j$th eigenvalue of $V_n$ is comparable to $n/j$, so its effective rank $r_n$ grows like the harmonic sum $H_d$. Estimating the variance and the envelope row by row gives the correct order $\sqrt n$ for fixed $p$. What if we estimate the norm using a finite family of Hilbert seminorms? Even the best choice among the norming families of the trace form considered here gives order $\sqrt{nu}+u$, where $u=p\vee\log(eH_d)$. At fixed $p$ this costs a factor of at least $c_p\sqrt{\log(eH_d)}$. The discrepancy occurs even for independent observations.

In the next two examples the chain changes its refresh law over time. In the first we make a scalar observation rare. Its variance goes to zero with its frequency, while its oscillation stays of order one. In the second we sum weighted cross-Gram matrices with alternating signs. Between refreshes the matrix stays fixed, so the observations on a complete refresh interval cancel in pairs and at most one survives. Conditioning on the refresh intervals gives the sharp order $1+\sqrt{na w_*}$ at every horizon for fixed $p$, constant refresh probability $0<a\le1/2$ and largest weight $w_*$ (\cref{gram:thm:all-horizons}).

\subsection{Relation to earlier bounds}
The factor $p/\log p$ is familiar from the classical Rosenthal inequality for independent symmetric summands, where it is the order of the best constant \citep{johnson1985}. In \cref{thm:scalar-product} it multiplies a block envelope of order $p+\lambda_F$. A logarithm of the horizon also appears in the regenerative concentration bound of \citet[Theorem~6 and Section~3.3]{adamczak2008}. There the variance is measured over regeneration blocks.

For scalar sums, \citet{merlevedepeligrad2013} prove maximal Rosenthal inequalities for dependent sequences, and \citet{durmusmoulinesnaumovsamsonov2023} give nonasymptotic moment bounds for Markov chains. In the matrix setting, \citet{neemanshiward2024} allow the observation to change with time and assume a fixed kernel with an absolute spectral gap. Their Bernstein bound uses the marginal second moments. Peng, Xin and Zhang \citep[Theorem~2.3]{pengxinzhang2026} use long-run covariance in a maximal Rosenthal bound for a fixed observable of a uniformly ergodic chain. In our setting the kernels may have no common invariant law. We compute $V_n$ under the law of the chain up to time $n$, so it includes the cross terms for that particular observation schedule.

For changing kernels under $\psi$ dependence, \citet{vanwerdesanders2026} compare the terminal sum with a Gaussian matrix having the same entrywise covariance structure. For the maximum we use $V_n$ and its effective rank. The forward total-variation assumption also applies to the continuous-state refresh example below, where the pairwise $\psi$ coefficient is infinite at every positive lag. Another point of comparison is \citet[Theorem~10]{zanetti2026}. Under an averaged-product condition on the centered one-step norms, his sub-Gaussian terminal bound uses the operator and Frobenius oscillations. In \cref{sec:ptrf-models} we evaluate the oscillation and variance bounds on the same small-variance example.

\section{Main results}\label{sec:main-results}
Let $X_0,\ldots,X_n$ be a Markov chain, with $X_k$ taking values in a measurable space $E_k$. Write $P_k$ for the transition from time $k-1$ to time $k$. Given any initial law $\mu_0$, set $\mu_k=\mu_{k-1}P_k$, $P_{s,t}=P_{s+1}\cdots P_t$ and $P_{s,s}=I$. The kernels act on matrix fields entry by entry. The observation at time $k<n$ is a deterministic measurable field $F_k:E_k\to\Hd$, where $\Hd$ denotes the Hermitian $d\times d$ matrices. We assume
\[
 \mu_k F_k=0,\qquad \|F_k\|_\infty=\sup_{z\in E_k}\|F_k(z)\|\le L_k
\]
for deterministic $L_k\ge0$. Here $\|\cdot\|$ is the operator norm, $\tr$ is the unnormalized trace, and $\preceq$ denotes the Loewner order. We start each sum over $k<m$ at zero and include $S_0=0$ in the maximum. Both orders of each cross term appear in the expansion of $V_n=\E S_n^2$, which reads
\[
 V_n=\sum_{k<n}\mu_k(F_k^2)+
 \sum_{i<j<n}\mu_i\!\left(F_iP_{i,j}F_j+(P_{i,j}F_j)F_i\right).
\]
For a nonzero positive matrix $T$ put $\eff(T)=\tr T/\|T\|$.

\subsection{Backward potentials}
At time $k$ we can take the conditional mean of each remaining observation given $X_k$. Their sum is $G_k(X_k)$, where
\begin{equation}\label{inh-backward-system}
 G_n=0,\qquad G_k=F_k+P_{k+1}G_{k+1}
       =\sum_{j=k}^{n-1}P_{k,j}F_j .
\end{equation}
Since $\mu_kP_{k,j}=\mu_j$, we have $\mu_kG_k=0$. For
$\cF_k=\sigma(X_0,\ldots,X_k)$ let
\begin{equation}\label{inh-fine-martingale}
 D_{k+1}=G_{k+1}(X_{k+1})-(P_{k+1}G_{k+1})(X_k),
 \qquad M_m=\sum_{k<m}D_{k+1}.
\end{equation}
Given the past through time $k$, the two terms in $D_{k+1}$ have the same mean. Thus the $D_{k+1}$ are martingale differences. Their conditional squares are
$K_k(X_k)$ with $K_k=P_{k+1}(G_{k+1}^2)-(P_{k+1}G_{k+1})^2$. Sum the backward identity up to time $m$. Only the two endpoint potentials survive, giving
\begin{equation}\label{inh-pathwise}
 S_m=M_m+G_0(X_0)-G_m(X_m),\qquad 0\le m\le n .
\end{equation}
At time $n$ the final potential is zero. Condition on $\cF_0$ to see that both cross terms between $G_0(X_0)$ and $M_n$ have mean zero. For two distinct martingale differences, condition just before the later one. Their product has mean zero in either order. What remains is
\begin{equation}\label{inh-terminal-variance}
 V_n=\mu_0(G_0^2)+B,\qquad
 B:=\E M_n^2=\sum_{k<n}\mu_k K_k\preceq V_n .
\end{equation}

\subsection{Forward mixing in total variation}
\label{sec:tv}

We use the full total-variation (TV) norm
$\|\eta\|_{\mathrm{TV}}=\sup_{|f|\le1}|\eta f|$.
Assume there is an integer $\tau\ge1$ such that
\begin{equation}
 \sup_x\|P_{s,t}(x,\cdot)-\mu_t\|_{\mathrm{TV}}
 \le2\,4^{-\lfloor(t-s)/\tau\rfloor},
 \qquad 0\le s\le t\le n.
 \label{inh-forward-tv}
\end{equation}
We will need the largest amount of a nonnegative sequence $a=(a_0,\ldots,a_{n-1})$ that falls in a window of length $\tau$. Write
\begin{equation}
 \mathrm w_\tau(a)
 =\max_{0\le s<n}\sum_{k=s}^{\min(s+\tau,n)-1}a_k.
 \label{eq:window-mass}
\end{equation}

\begin{theorem}[The conditional-energy bound under total-variation mixing]
\label{thm:conditional-energy}
Let $n\ge1$, assume \eqref{inh-forward-tv}, and let the deterministic
Hermitian fields satisfy $\mu_kF_k=0$ and
$\|F_k\|_\infty\le L_k<\infty$ for $0\le k<n$.
For the backward potentials and conditional squares in
\eqref{inh-backward-system}--\eqref{inh-terminal-variance}, put
\begin{equation}
 \begin{gathered}
 g=\max_{k\le n}\|G_k\|_\infty,\qquad
 \kappa_k=\|K_k\|_\infty,\qquad
 W_L=\mathrm w_\tau(L),\qquad W_K=\mathrm w_\tau(\kappa),\\
 h=\min\{W_L,\max\{g,\sqrt{W_K}\}\}.
 \end{gathered}
 \label{eq:energy-parameters}
\end{equation}
Then $0\preceq K_k\preceq\kappa_kI_d$, $\kappa_k\le g^2$,
$K_{n-1}=0$, and $g\le(5/3)h$. For every deterministic nonzero
positive semidefinite matrix $T\succeq V_n$ and every real $p\ge2$,
\begin{equation}
 \left\|\max_{m\le n}\|S_m\|\right\|_{L^p}
 \le C\{\sqrt{q_T\|T\|}+q_Th\},\qquad
 q_T=p\vee\log\frac{e\operatorname{tr}T}{\|T\|}.
 \label{eq:energy-main}
\end{equation}
More precisely, set
$B=\mathbb E M_n^2=V_n-\mu_0(G_0^2)$.
For every deterministic nonzero $T\succeq B$, the right side of
\eqref{eq:energy-main} bounds
$\|\max_m\|M_m\|\|_{L^p}$, and adding $2g$ bounds the maximal
partial sum. If $B=0$, the maximal partial sum is at most $2g$ almost surely;
if $V_n=0$, it is at most $g$ almost surely. The constant $C$ is numerical.
\end{theorem}

\subsection{Contraction between checkpoints}
\label{sec:l2-intrinsic}

For $1\le k<n$, let
\[
 \sigma_k=\|P_k\|_{L^2_0(\mu_k)\to L^2_0(\mu_{k-1})}\in[0,1],
\]
where the norm is taken on real centered functions and is zero if the
domain is trivial. Suppose there are deterministic checkpoints
$0=t_0<t_1<\cdots<t_J=n$ such that
\begin{equation}\label{l2q:eq:checkpoint}
 \prod_{k=t_a+1}^{t_{a+1}}\sigma_k\le e^{-1},
 \qquad 0\le a\le J-2,
 \qquad
 W=\max_{0\le a<J}\sum_{k=t_a}^{t_{a+1}-1}L_k.
\end{equation}
The checkpoints can be unevenly spaced. We require contraction only up to the start of the last interval, so for $J=1$ there is no contraction requirement. In \eqref{l2q:eq:checkpoint} we take the norm at each step and then multiply. This product bounds the norm of the whole block kernel.

\begin{theorem}[Linear checkpoint bound]\label{l2q:thm:main}
Under \eqref{l2q:eq:checkpoint}, the following bounds hold with a universal constant $C$.
\begin{enumerate}[label=\textup{(\alph*)},leftmargin=2em]
\item If $V_n\ne0$, then for every real $p\ge2$, with
$q=p\vee\log(e\tr V_n/\|V_n\|)$,
\begin{equation}\label{l2q:eq:main}
 \left\|\max_{0\le m\le n}\|S_m\|\right\|_{L^p}
 \le C\{\sqrt{q\|V_n\|}+qW\}.
\end{equation}
\item If $V_n\ne0$, then for every
$x\ge2\vee\log(e\tr V_n/\|V_n\|)$,
\[
 \mathbb P\left\{\max_{m\le n}\|S_m\|
     >C\bigl(\sqrt{x\|V_n\|}+xW\bigr)\right\}\le e^{-x}.
\]
\item If $V_n=0$, then $S_0=S_n=0$ almost surely, and
$S_m=0$ almost surely whenever $1\le m<n$ and $\sigma_m<1$.
Moreover, $\max_{m\le n}\|S_m\|\le W$ almost surely.
\end{enumerate}
\end{theorem}

If $\sigma_k\le1-\delta$ and $L_k\le L$, take intervals of length $\lceil1/\delta\rceil$. This gives a remainder $CqL/\delta$. We return to the choice of checkpoints in \cref{sec:choose-windows}, where we show how to choose them under an averaged condition on the products.

\subsection{Contraction of product kernels}

For $s<t$, denote the norm of $P_{s,t}:L^2_0(\mu_t)\to L^2_0(\mu_s)$ by
$\|P_{s,t}\|_0$. Suppose that, for constants $K\ge1$ and $\gamma>0$,
\begin{equation}\label{eq:scalar-product-envelope}
 \|P_{s,t}\|_0\le K e^{-\gamma(t-s)},\qquad 0\le s<t\le n.
\end{equation}
To see how the hypothesis arises, partition time into blocks of a fixed length $b$ and suppose each complete block kernel has centered norm at most $e^{-1}$. Only the first and last blocks met by an interval can be cut short. An interval of length $t-s$ therefore contains at least $(t-s)/b-2$ complete blocks.
Submultiplicativity gives \eqref{eq:scalar-product-envelope} with
$K=e^2$ and $\gamma=1/b$. We now take scalar observations bounded by one and write
\[
 A=\sum_{k<n}\mu_k(F_k^2),\qquad \lambda_F=\log(e+A).
\]

\begin{theorem}[Scalar bounds under contraction of product kernels]\label{thm:scalar-product}
\begin{enumerate}[label=\textup{(\alph*)},leftmargin=2em]
\item Under \eqref{eq:scalar-product-envelope}, assume that $|F_k|\le1$
and $V_n=\E S_n^2\le v_0$. For all real $p\ge2$,
\begin{equation}\label{eq:scalar-product-upper}
 \left\|\max_{j\le n}|S_j|\right\|_{L^p}
 \le C_{K,\gamma,v_0}\,\frac{p(p+\lambda_F)}{\log(e+p)} .
\end{equation}
\item For each sufficiently large integer $r$ there is a stationary finite-state
Markov chain with transition matrix $Q_r$, a centered scalar field of absolute
value at most one, and a horizon $n_r$ such that
\[
 \|Q_r\|_0=1,\qquad \|Q_r^{65}\|_0<e^{-1},\qquad
 \lambda_F=r\log4-2\log r+O(1).
\]
Along this family $V_{n_r}\to17/36$ and
$\|S_{n_r}\|_{L^r}\ge c r^2/\log r$ for a numerical $c>0$.
\end{enumerate}
\end{theorem}

Keep $K,\gamma,v_0$ fixed and let $p\asymp\lambda_F\to\infty$. The upper bound in part (a) is then of order $p^2/\log p$. In part (b) one choice of these three constants works for the whole family, and the terminal sum alone reaches that order. The example also works with $p=\lambda_F$, since eventually $\lambda_F\ge r$ and $L^p$ norms increase with $p$. For comparison, under \eqref{l2q:eq:checkpoint}, fixing $W$ and bounding the scalar variance $V_n$ gives $O(p)$ by \eqref{l2q:eq:main}.\par

\section{Proof under checkpoint contraction}\label{sec:checkpoint-proof}
A cut inside a checkpoint interval leaves a backward potential at each end of the block. We need to choose the cuts so that the squares of these endpoint terms have a small sum. The same energy estimate will also control the largest potential at the original checkpoints.

\subsection{Weighted energy and checkpoint tails}

The scalar contraction estimate applies to each real and imaginary coordinate. Summing the squared estimates gives the vector case and, for a Hilbert--Schmidt matrix field,
\begin{equation}\label{l2q:eq:contraction}
 \|P_{s,t}Z\|_{L^2(\mu_s;\mathrm{HS})}
 \le\left(\prod_{k=s+1}^t\sigma_k\right)
       \|Z\|_{L^2(\mu_t;\mathrm{HS})},\qquad \mu_tZ=0,\quad 0\le s\le t<n.
\end{equation}
For the backward fields and the innovation martingale in
\eqref{inh-backward-system}--\eqref{inh-pathwise}, write
\[
 B=\mathbb E M_n^2=V_n-\mu_0(G_0^2),\qquad
 c_k=1-\sigma_k^2\quad(1\le k<n),\qquad
 e_k=\mu_k\tr G_k^2.
\]
Fix $u\in\mathbb C^d$ and apply the centered contraction estimate to the potential in that direction. This gives
\[
 u^*\mathbb E D_k^2u
 =\mu_k\|G_ku\|_2^2-\mu_{k-1}\|(P_kG_k)u\|_2^2
 \ge c_k\,u^*\mu_k(G_k^2)u.
\]
Sum over the innovations in the orthogonal decomposition
\eqref{inh-terminal-variance} to get
\begin{equation}\label{l2q:eq:weighted-energy}
 \mu_0(G_0^2)+\sum_{k=1}^{n-1}c_k\mu_k(G_k^2)\preceq V_n,
 \qquad \sum_{k=1}^{n-1}c_ke_k\le\tr B.
\end{equation}
In the scalar case this is the usual energy estimate for the Poisson equation
\citep{sethuramanvaradhan2005,peligrad2012nonhomogeneous}.
The checkpoint assumption tells us how much weight is available in each nonfinal interval, since
\begin{equation}\label{l2q:eq:mass}
 \sum_{k=t_a+1}^{t_{a+1}}c_k
 \ge1-\prod_{k=t_a+1}^{t_{a+1}}\sigma_k^2
 \ge c_*:=1-e^{-2},\qquad a\le J-2.
\end{equation}

\begin{lemma}[Potential tails on the original checkpoints]
\label{l2q:lem:tails}
Suppose $W>0$ and put $g_a=\|G_{t_a}(X_{t_a})\|$, $0\le a<J$.
For $t\ge8W$,
\begin{equation}\label{l2q:eq:potential-tail}
 \sum_{a<J}\mathbb P\{g_a>t\}
 \le C_*\frac{\tr B}{t^2}e^{-t/(4W)},
 \qquad C_*=\frac{4e}{1-e^{-2}}.
\end{equation}
Writing $Z=\max_{a<J}g_a$ and
$\Lambda=\log(e+\tr V_n/W^2)$, one also has
\begin{equation}\label{l2q:eq:potential-moment}
 \mathbb P\{Z>4W(y+\Lambda)\}\le e^{-y}\quad(y\ge2),
 \qquad \|Z\|_{L^p}\le CW(p+\Lambda)\quad(p\ge2).
\end{equation}
\end{lemma}

\begin{proof}
Fix $t\ge8W$ and put $r=\lfloor t/(2W)\rfloor$ and $h=\lfloor r/2\rfloor$.
If $J-a\le r$, there are so few intervals left that
$\|G_{t_a}\|_\infty\le(J-a)W\le t/2$.
For an earlier checkpoint, look ahead to
$I_a=\{t_{a+h}+1,\ldots,t_{a+r}\}$.
At any $j\in I_a$ we can split the backward sum as
\[
 G_{t_a}=\sum_{k=t_a}^{j-1}P_{t_a,k}F_k+P_{t_a,j}G_j.
\]
The first term costs at most $rW\le t/2$. The second has crossed at least $h$ complete intervals, so the product of the individual norms between $t_a$ and $j$ is at most $e^{-h}$. Apply Chebyshev's inequality to that term and use \eqref{l2q:eq:contraction} to get
\[
 \mathbb P\{g_a>t\}\le\frac{4e^{-2h}}{t^2}e_j.
\]
This bound holds for every index in $I_a$. Average it with weights $c_j$. The denominator is large enough because $I_a$ contains $r-h$ complete contracted intervals and \eqref{l2q:eq:mass} gives $\sum_{j\in I_a}c_j\ge c_*(r-h)$. We get
\[
 \mathbb P\{g_a>t\}
 \le\frac{4e^{-2h}}{c_*(r-h)t^2}\sum_{j\in I_a}c_je_j.
\]
In the sum over $a$, each transition index is counted at most $r-h$ times. This cancels the same factor in the denominator. Now apply \eqref{l2q:eq:weighted-energy} and use
$2h\ge r-1>t/(2W)-2\ge t/(4W)-1$ for $t\ge8W$ to obtain \eqref{l2q:eq:potential-tail}.

At $t=4W(y+\Lambda)$, the union bound in
\eqref{l2q:eq:potential-tail} is at most
$C_*e^{-y}/[16(y+\Lambda)^2]\le e^{-y}$ for $y\ge2$.
The moment bound follows by comparison with an exponential random
variable, whose $L^p$ norm is at most $Cp$.
\end{proof}

\subsection{Averaging over cuts}
Write $V=V_n$ and put $N_j=\E[S_n\mid\cF_j]=S_j+G_j(X_j)$.

\begin{lemma}[Block sums with controlled total variance]\label{chk:lem:cut}
There are centered Hermitian random matrices $Z_0,\dots,Z_{J-1}$ with
\[
 \sum_i Z_i=S_n,\qquad \|Z_i\|\le2W,\qquad
 B_*:=\sum_i\E Z_i^2\preceq C_0 V,\qquad C_0=3+6/c_* .
\]
For each residue class of $i$ modulo four, the $Z_i$ are functions of successive states of a Markov sequence with centered one-step norms at most $e^{-1}$.
\end{lemma}

\begin{proof}
Write $G_j$ for $G_j(X_j)$ inside expectations. Take the cuts independently of the path, fixing $C_0'=0,\ C_J'=n$. For $1\le i<J$, draw $C_i'\in(t_{i-1},t_i]$ independently with probabilities proportional to $c_k$. We use these draws to define an average. Put
\[
 R_i=S_{C_{i+1}'}-S_{C_i'},\qquad Z_i=\E_{\rm cuts} R_i
\]
with the path held fixed in the last expectation. Since the cuts are strictly ordered, the unaveraged sums telescope on every path. Each sum uses at most two adjacent checkpoint intervals. Fixing the cuts first shows that each sum is centered under the path law.

For fixed cuts we have $R_i=N_{C_{i+1}'}-N_{C_i'}+G_{C_i'}-G_{C_{i+1}'}$. The martingale part contributes $V-\E G_0^2$ to the sum of expected squares, by orthogonality. For the potentials we average over the cuts. Our choice of probabilities lets us apply \eqref{l2q:eq:weighted-energy}--\eqref{l2q:eq:mass} directly, giving
\[
 \sum_{i=0}^{J}\E G_{C_i'}^2\preceq c_*^{-1}V ,
\]
with expectation over the path and the cuts. Apply $(A+B+C)^2\preceq3(A^2+B^2+C^2)$ to the three terms in each block. Each internal endpoint occurs twice. Finally $Z_i^2\preceq \E_{\rm cuts}R_i^2$, which gives the variance bound for the averaged sums.

After averaging, $Z_i$ depends only on the path in the fixed window $[t_{\max(0,i-1)},\,t_{i+1}-1]$. For $i,i+4$ the two windows are disjoint. Between them lies the whole nonfinal transition block $(t_{i+1},t_{i+2}]$. The windows in one residue class form a Markov sequence because the conditional law of the next window depends on the past only through the last state of the current window. To bound its transition norm, take a centered function on the next window and condition on its first state. Carry this conditional mean back across the gap and evaluate it at the last state of the current window. Conditioning and evaluation here preserve centering and have norm at most one. The transition across the gap has norm at most $e^{-1}$ by \eqref{l2q:eq:checkpoint}. We need this estimate only when a next window exists.
\end{proof}

\subsection{A matrix exponential estimate at a fixed gap}

Consider a possibly time-inhomogeneous Markov chain $Y_1,\ldots,Y_N$. Assume its centered one-step norms between successive marginal laws are at most $\rho=e^{-1}$. Write $f_i=f_i(Y_i)$ for centered Hermitian observations bounded by $L$. We keep each marginal second moment inside the exponential so that we can use the matrix variance bound for the blocks.

\begin{lemma}[A compensated trace bound]\label{chk:lem:mgf}
With $B_i=\E f_i^2$ and $|\theta|L\le1/16$,
\begin{equation}\label{chk:eq:mgf}
 \E\tr\exp\!\left(\theta\sum_i f_i-8\theta^2\sum_i B_i\right)\le d .
\end{equation}
\end{lemma}

\begin{proof}
Work on the Hilbert space of $d\times d$ matrices with the Hilbert--Schmidt norm. For Hermitian $H$, put $\mathcal J(H)Z=(HZ+ZH)/2$. The map from $H$ to this operator is positive and unital. Left and right multiplication, $L_H Z=HZ$ and $R_H Z=ZH$, commute. The difference in $\mathcal J(H)^2\preceq\mathcal J(H^2)$ is $(L_H-R_H)^2/4$.

Consider one time and drop the subscript. Write $H=\theta f-8\theta^2 B$, $T=\mathcal J(H)$, and $D=\mathcal J(B)$. On the marginal $L^2$ space of Hilbert--Schmidt-valued functions, let $\Pi$ be the projection onto constants. Set $A=\Pi+\sqrt{\rho}(I-\Pi)$. We will show that
\begin{equation}\label{chk:eq:onestep}
 A e^T A\preceq I ,
\end{equation}
where the exponential acts pointwise. We have $0\preceq D\preceq L^2 I$ and $\|T\|\le 1/16+8/16^2=3/32$. The first two moments are
\[
 \E T=-8\theta^2D,\qquad
 \E T^2=\theta^2\E\mathcal J(f)^2+64\theta^4D^2
       \preceq \tfrac54\theta^2D.
\]
Centering removes both cross terms in the square. Split the marginal space into constants and centered functions. On the constant block, $e^t\le1+t+t^2$ for $|t|\le1/8$ bounds $A e^T A$ by $I-(8-5/4)\theta^2D$. The centered block has upper bound $\rho e^{1/8} I<I/2$. For the off-diagonal block $K=\sqrt{\rho}\Pi(e^T-I)(I-\Pi)$ we have
\[
 KK^*\preceq \rho\,\E(e^T-I)^2
       \preceq 2\rho\,\E T^2
       \preceq (5\rho/2)\theta^2D .
\]
Here we identify the constant functions with the Hilbert--Schmidt space by isometry. Take the Schur complement of the centered block of $I-Ae^TA$. That block is at least $I/2$, so the complement is at least $(27/4)\theta^2D-2KK^*\succeq(27/4-5/e)\theta^2D\succeq0$. This proves \eqref{chk:eq:onestep}, including when $D\succeq0$ is singular.

We now return to the sequence. For real $s$, set $U_i=\exp((1+is)H_i/2)$ and let $\mathcal M_i$ act pointwise by $Z\mapsto U_i ZU_i^*$. In its polar decomposition the positive part is $e^{T_i}$ and the unitary part $\mathcal W_i$ is conjugation by $e^{isH_i/2}$. The two parts commute because the left and right actions of the same Hermitian matrix commute. Splitting the positive part in half gives $A_i\mathcal M_i A_i=(e^{T_i/2}A_i)^*\mathcal W_i(e^{T_i/2}A_i)$, so
\[
 \|A_i\mathcal M_i A_i\|\le \|e^{T_i/2}A_i\|^2\le1 .
\]
Let $Q_i$ carry functions of state $i+1$ back to state $i$, coordinate by coordinate. The operator $C_i=A_i^{-1}Q_iA_{i+1}^{-1}$ identifies the constant subspaces and acts as $\rho^{-1}Q_i$ on centered functions. Thus $\|C_i\|\le1$. With the constant vector $I_d$ at both ends, successive conditioning gives
\[
 \E\|U_1\cdots U_N\|_{\HS}^2
  =\langle I_d,\mathcal M_1Q_1\mathcal M_2\cdots Q_{N-1}\mathcal M_N I_d\rangle
  \le\|I_d\|_{\HS}^2=d .
\]
For the inequality, insert $Q_i=A_iC_iA_{i+1}$ between successive factors. Since $A_1 I_d=A_N I_d=I_d$, this pairs each multiplication operator with a contraction on either side as in the preceding bound. This use of the Hilbert--Schmidt space follows \citet[Lemma~7]{kachaiev2026}. Estimate \eqref{chk:eq:onestep} is where the variance term enters.

It remains to pass from the ordered product to the exponential of the sum. Apply the multivariate Golden--Thompson inequality \citep[Corollary~3.3]{sutterbertatomamichel2017} to $H_i/2$ with the Schatten $2$-norm. Scalar Jensen then gives, on each path,
\[
 \tr e^{\sum_i H_i}
 \le \int_{\mathbb R}\|U_1(s)\cdots U_N(s)\|_{\HS}^2
           \frac{\pi\,ds}{2(\cosh(\pi s)+1)} .
\]
For each value of the integration variable the expected squared norm is at most $d$. The density has integral one, giving \eqref{chk:eq:mgf}.
\end{proof}

\subsection{Terminal and maximal bounds}
\begin{proof}
First suppose $V\ne0$. We have $W>0$ since $W=0$ would make every observation vanish. Write $v=\|V\|$, $r_n=\tr V/v$ and $q=p\vee\log(e r_n)$. For the four classes in \cref{chk:lem:cut}, let $T_\ell=\sum_{i\equiv\ell\,(4)}Z_i$ and $B_\ell=\sum_{i\equiv\ell\,(4)}\E Z_i^2$. If $|s|W\le1/128$, Lemma~\ref{chk:lem:mgf} applies to each class with $\theta=4s$. To put the classes back together, use convexity of $H\mapsto\tr e^H$ on Hermitian matrices, which gives
\begin{align}
 \E\tr e^{s S_n-32s^2B_*}
 &\le \tfrac14\sum_{\ell=0}^3 \E\tr e^{4sT_\ell-128s^2B_\ell}
 \le d. \label{chk:eq:combined}
\end{align}
To remove the dimension term, subtract the constant and linear parts of the exponential. With $\phi(u)=e^u-1-u$ and $\E S_n=0$, \eqref{chk:eq:combined} becomes
\begin{equation}\label{chk:eq:phi}
 \E\tr\phi(\pm s S_n-32s^2 B_*)\le32s^2\tr B_*,\qquad 0\le sW\le1/128 .
\end{equation}
For $v,W>0$, fix $x\ge1$ and take $s=\min\{\sqrt{x/v},1/(128W)\}$. Set $u=(3x+32C_0s^2v)/s$. If $\lambda_{\max}(\pm S_n)>u$, the largest eigenvalue of $\pm sS_n-32s^2B_*$ exceeds $3x$. The scalar $\phi$ is nonnegative and increasing on the positive half-line, so \eqref{chk:eq:phi} bounds this probability by $32 C_0 r_n x/\phi(3x)$. Now $u\le C(\sqrt{xv}+xW)$. Applying both signs gives
\begin{equation}\label{chk:eq:terminal}
 \Pp\{\|S_n\|>C(\sqrt{xv}+xW)\}\le C_1 r_n e^{-2x},\qquad x\ge1 .
\end{equation}
To pass to moments, put $x_0=\log(e C_2 r_n)$ with $C_2\ge\max(1,C_1)$. At $x=x_0+y$, $y\ge0$, the right side of \eqref{chk:eq:terminal} is at most $e^{-y}$. A unit exponential variable has $L^p$ norm $O(p)$, so comparison gives $\|\|S_n\|\|_{L^p}\le C(\sqrt{qv}+qW)$.

At a checkpoint the identity is $S_{t_a}=N_{t_a}-G_{t_a}(X_{t_a})$. Doob's inequality for the scalar submartingale $\|N_{t_a}\|$ bounds its maximum in $L^p$ by $2\|\|S_n\|\|_{L^p}$. For the potential term use \eqref{l2q:eq:potential-moment}. The two elementary bounds $e+r_n z\le e r_n(1+z)$ and $\log(1+z)\le\sqrt z$ for $z\ge0$ give
\[
 CW\{p+\log(e+r_n v/W^2)\}\le C\{qW+\sqrt v\}.
\]
Within a checkpoint interval the sum moves by at most $W$ from its initial value. This gives part (a) at all times. For part (b), take $p=x$ and apply Markov's inequality at $e$ times the moment bound.

It remains to check $V_n=0$. The orthogonal decomposition and \eqref{l2q:eq:weighted-energy} give $G_0(X_0)=M_m=0$ almost surely for every $m$, and $G_m(X_m)=0$ whenever $\sigma_m<1$. The partial sum at each such index vanishes. Every nonfinal interval contains an index $j\in(t_a,t_{a+1}]$ with $\sigma_j<1$, by the product condition. Measure the partial sums from that index, where $S_j=0$. Getting to any $m\in[t_a,t_{a+1})$ costs total envelope at most $W$, so $\|S_m\|\le W$. In the final interval we can measure from $S_n=0$. All these assertions concern finitely many indices and hold simultaneously almost surely. This proves part (c).
\end{proof}

\subsection{Choosing the checkpoint intervals}\label{sec:choose-windows}

For a common envelope $L_k\le L$, the averaged-product condition
\[
 \sum_{j=1}^{t+1}\prod_{k=j}^t\sigma_k\le\lambda^{-1}
 \qquad(1\le t<n,\ 0<\lambda\le1)
\]
allows a partition with $W\le\lceil e/\lambda\rceil L$. Take $w=\lceil e/\lambda\rceil$ and look at a complete window of $w$ steps. Each of the $w+1$ suffix products, including the empty product, is at least the product over the whole window. Thus the full product is at most $1/((w+1)\lambda)\le e^{-1}$. Checkpoints spaced every $w$ observations give a remainder of order $qL/\lambda$ in \eqref{l2q:eq:main}.

\subsection{Necessary orders of the checkpoint remainder}

\begin{proposition}\label{chk:rmk:necessity}
Fix an integer $\tau\ge1$. In both constructions below the chain is stationary on two states, \eqref{l2q:eq:checkpoint} holds with $W=\tau$, and the observation envelopes are at most one. For every real $p\ge2$ there is a scalar example with maximal $L^p$ norm at least $pW/(4e)$. For every integer $m\ge2$ there is a diagonal example in dimension $d=16^m$ with $V_n=v_bI_d$, $v_b>0$, whose maximal $L^2$ norm is at least $(\log(ed))W/8$. The ratios of the variance terms in \eqref{l2q:eq:main} to these lower bounds tend to zero as $p\to\infty$ and as $m\to\infty$, respectively.
\end{proposition}

\begin{proof}
Let $\mu=\operatorname{Bernoulli}(\varepsilon)$ and take $P=\rho I+(1-\rho)\Pi_\mu$,
where $\rho=4^{-1/\tau}$ and $\Pi_\mu$ draws a fresh state with law $\mu$.
Start from $\mu$. The centered one-step norm is $\rho$ and each complete interval
of $\tau$ steps has product $1/4$. For $0<\varepsilon<1/2$, the centered
field $f(z)=(z-\varepsilon)/(1-\varepsilon)$ has envelope one, $Pf=\rho f$,
and $\mu f^2=\varepsilon/(1-\varepsilon)$. The variance of a sum over $b$ steps
is therefore
\[
 v_b=\frac{\varepsilon}{1-\varepsilon}
 \left[b+2\sum_{h=1}^{b-1}(b-h)\rho^h\right]
 \le C b\tau\frac{\varepsilon}{1-\varepsilon},
\]
using $(1-\rho)^{-1}\le C\tau$. For the scalar lower bound, consider the event that the chain starts at one and keeps its state. Take $\varepsilon=e^{-p}$, $n=\lceil p\tau\rceil$, and $F_k=f$. All observed states are one with probability at least $\varepsilon\rho^{n-1}\ge(4e)^{-p}$. On this event $S_n=n$, which yields the stated moment bound. The variance contributes only $\sqrt{p v_n}/(p\tau)\le C\sqrt{\varepsilon/(1-\varepsilon)}$ on the same scale.

In the diagonal example, give each coordinate its own time interval. For $d=16^m$ take $\varepsilon=2^{-m}$, $b=m\tau$ and $T=\tau+b$. For $0\le j<d$, set $F_k=0$ during the first $\tau$ observations in $[jT,(j+1)T)$ and $F_k=f e_{j+1}e_{j+1}^*$ during the last $b$. The projections onto distinct coordinates have zero product. At $n=dT$ stationarity therefore gives $V_n=v_b I_d$.

Use independent coins for the refresh decisions and independent draws for the new states. In interval $j$ ask for at least one refresh in steps $jT+1,\ldots,jT+\tau$, with last refreshed value one, followed by no refresh for $b-1$ steps. Different intervals use disjoint coins and draws. The probability in each interval is $(1-\rho^\tau)\varepsilon\rho^{b-1}\ge(3/4)d^{-3/4}$. With probability at least $1-\exp(-(3/4)d^{1/4})\ge1-e^{-3}$ this happens in some interval. Its coordinate alone gives $\|S_n\|\ge b$, and hence $\|\|S_n\|\|_{L^2}\ge b\sqrt{1-e^{-3}}$. Here $q=\log(ed)\le4m$ and $\sqrt{qv_b}/(q\tau)\le C\sqrt{\varepsilon/(1-\varepsilon)}$. In both examples an active interval of $\tau$ observations gives $W=\tau$.
\end{proof}

\section{Scalar sums under contraction of product kernels}
\label{sec:scalar-product-proof}

For the upper bound in \cref{thm:scalar-product} we cut the path into deterministic blocks and truncate the backward potentials at their endpoints. This keeps the block sums bounded and still lets us control the sum of their variances. The logarithmic gain comes from looking at every other block. A gap of length $C\log(e+p)$ leaves enough contraction to use a larger exponential parameter.

\subsection{Potential moments and an exponential estimate}

Write $a_j=\mu_j(F_j^2)$ and $A=\sum_{j<n}a_j$, so that
$\lambda_F=\log(e+A)$. In this section $|F_j|\le1$. Set $\omega_0=1$
and $\omega_h=\min\{1,Ke^{-\gamma h}\}$ for $h\ge1$. For $r\ge2$,
\begin{equation}\label{sp:potential}
 \left(\sum_{j<n}\mu_j|G_j|^r\right)^{1/r}
 \le A^{1/r}\sum_{h\ge0}\omega_h^{2/r}
 \le C_{K,\gamma}\,r A^{1/r}.
\end{equation}
To see the first inequality, fix the lag $h$. The term $P_{j,j+h}F_{j+h}$ has absolute value at most one, so its $r$th absolute moment is bounded by its squared $L^2(\mu_j)$ norm, which is at most $\omega_h^2a_{j+h}$. Sum over $j$, with terms beyond the horizon $j+h\ge n$ set to zero. Minkowski's inequality now lets us sum the resulting norms over $h$ in \eqref{inh-backward-system}. The remaining series is geometric.

\begin{lemma}\label{sp:lem:mgf}
Let $Z_i$ be a centered real function of the $i$th state of a finite
Markov sequence, $1\le i\le l$. Suppose $|Z_i|\le b$ and each
transition has centered $L^2$ norm at most $\eta\in(0,1)$. If
$\eta e^{|\theta|b}\le 1/2$, then
\begin{equation}\label{sp:mgf}
 \log\E\exp\!\left(\theta\sum_{i=1}^l Z_i\right)
 \le \tfrac32\theta^2 e^{|\theta|b}\sum_{i=1}^l \E Z_i^2.
\end{equation}
\end{lemma}

\begin{proof}
Let $\Pi_i$ be the orthogonal projection onto constants in the $i$th marginal $L^2$ space, and put $T_i=\Pi_i+\sqrt{\eta}(I-\Pi_i)$. We can split the contraction of each transition $Q_i$ between its two ends. Indeed, $Q_i$ maps constants to constants and centered functions at time $i+1$ to centered functions at time $i$. Write $Q_i=T_i C_i T_{i+1}$, where $C_i$ acts as the identity on constants and as $\eta^{-1}Q_i$ on centered functions. Both restrictions are contractions, so $\|C_i\|\le1$. If $U_i$ is multiplication by $e^{\theta Z_i}$, it now suffices to bound $\prod_i\|T_i U_i T_i\|$. This follows by conditioning successively and using $T_i1=1$ at the endpoints.

Write $v_i=\E Z_i^2$ and $z=|\theta|b$. Decompose $T_i U_i T_i$ into blocks on the constant and centered subspaces. On constants the entry satisfies
\[
 1\le a_i=\E e^{\theta Z_i}
       \le 1+\tfrac12\theta^2 e^z v_i .
\]
The lower bound is Jensen's inequality, and the upper bound follows from Taylor's formula and centering. On centered functions the diagonal block has norm at most $\eta e^z\le1/2$. For the off-diagonal block, compare the exponential with the constant one. Its squared norm is $\eta\,\operatorname{Var}(e^{\theta Z_i})\le
 \eta\theta^2 e^{2z}v_i$. We can now bound the quadratic form using just the norms of the constant and centered parts of a vector. The resulting two-by-two matrix has diagonals $a_i,1/2$ and off-diagonal entry equal to the norm of the off-diagonal block. Its largest eigenvalue is at most
\[
 a_i+\frac{\eta\theta^2 e^{2z}v_i}{a_i-1/2}
 \le 1+\tfrac32\theta^2 e^z v_i .
\]
Multiplication over $i$ gives \eqref{sp:mgf}.
\end{proof}

\subsection{Truncation at the block endpoints}

\begin{proof}[Proof of \cref{thm:scalar-product}\textup{(a)}]
Let $g_j=G_j(X_j)$ and $N_j=\E[S_n\mid\cF_j]=S_j+g_j$. We truncate at height $B=C_1r$, where $r=p+\lambda_F$ and $C_1$ depends only on $K,\gamma$. Write $h_j=(-B)\vee(g_j\wedge B)$ for the truncated potential and $d_j=h_j-g_j$ for the error. The moment estimate \eqref{sp:potential} gives
\[
 \sum_{j=0}^n\E d_j^2
 \le B^{2-r}A(C_{K,\gamma}r)^r\le1,
 \qquad
 \left\|\max_{0\le j\le n}|g_j|\right\|_{L^p}
 \le C_{K,\gamma}r A^{1/r}\le C_{K,\gamma}'r .
\]
For the squared errors we use $A\le e^{\lambda_F}$. Since $r=p+\lambda_F\ge3$, we can take $C_1$ large enough that $C_1^2r^2e^{\lambda_F}(C_{K,\gamma}/C_1)^r\le1$. For the maximum, bound its $L^r$ norm by summing the individual moments.

Choose an integer $m\ge1$ of order $\log(e+p)$ with
$Ke^{-\gamma m}\le(e+p)^{-4}$. Divide $[0,n]$ at
$t_i=\min(im,n)$, $0\le i\le J=\lceil n/m\rceil$. For $0\le i<J$ put
\[
 Z_i'=S_{t_{i+1}}-S_{t_i}+h_{t_{i+1}}-h_{t_i},
 \qquad Z_i=Z_i'-\E Z_i',\qquad b=2(m+2B).
\]
Truncation ensures $|Z_i|\le b$. Since $g_n=0$ and $\E S_n=0$, summing the centered blocks gives $\sum_iZ_i=S_n-(h_0-\E h_0)$. To estimate variances, return to the martingale. Each block has the form $Z_i'=N_{t_{i+1}}-N_{t_i}+d_{t_{i+1}}-d_{t_i}$. The martingale increments are orthogonal, and each endpoint error is counted at most twice. This gives
\[
 \sum_i \E Z_i^2
 \le 3\sum_i\E(N_{t_{i+1}}-N_{t_i})^2+6\sum_{j=0}^n\E d_j^2
 \le 3V_n+6 .
\]
Here the martingale sum of squares equals $V_n-\E N_0^2$.

Each $Z_i$ uses the path $X_{t_i},\ldots,X_{t_{i+1}}$, including both endpoints. Consider the even segments on their own, and then the odd ones. Within either class the segments form a Markov sequence. To carry a function of segment $i+2$ back to segment $i$, condition on $X_{t_{i+2}}$, apply $P_{t_{i+1},t_{i+2}}$, and evaluate at the last state of the earlier segment. Whenever segment $i+2$ exists, the intervening block has its full length $m$. The centered transition norm is thus at most $\eta=(e+p)^{-4}$ even when the final segment is short.

This gap lets us take $\theta=\log(e+p)/(2b)$. It gives $\eta e^{\theta b}\le1/2$, while $b\ge2B$ and $B\ge C_1p$ give $\theta^2e^{\theta b}\le C_{K,\gamma}$. Apply \cref{sp:lem:mgf} with both signs to each parity sum $U$. We get
$\E e^{\theta |U|}\le \E e^{\theta U}+\E e^{-\theta U}
\le 2\exp(C_{K,\gamma}(3v_0+6))$.
Since $x^p\le(p/(e\theta))^pe^{\theta x}$ for $x\ge0$, this yields $\|U\|_{L^p}\le C_{K,\gamma,v_0}p/\theta$. To recover $\|S_n\|_{L^p}$, add the two parity sums and the initial correction $h_0-\E h_0$, whose absolute value is at most $2B$. At earlier times use $S_j=N_j-g_j$. Doob's maximal inequality for the martingale and the bound on the largest potential give
\[
 \left\|\max_{j\le n}|S_j|\right\|_{L^p}
 \le \frac{p}{p-1}\|S_n\|_{L^p}
       +\left\|\max_{j\le n}|g_j|\right\|_{L^p}
 \le C_{K,\gamma,v_0}\frac{p(p+\lambda_F)}{\log(e+p)} ,
\]
using $b\le C_{K,\gamma}(p+\lambda_F)$.
\end{proof}

\begin{remark}[One stationary chain and one observable]\label{sp:rem:fixed}
Suppose $P$ and its stationary law $\pi$ are fixed, $|f|\le1$,
$\pi f=0$, and $\|P^h\|_{L^2_0(\pi)}\le Ke^{-\gamma h}$ for $h\ge1$.
If $\E S_n^2$ stays bounded along a sequence $n\to\infty$ for this
same $f$, then $\|\max_{j\le n}|S_j|\|_{L^p}
\le C_{K,\gamma}(p+\log(n+1))$ for all $n$ and $p\ge2$.
To see why fixing the observable matters, solve the Poisson equation once for the chain. The series $g=\sum_{h\ge0}P^hf$ converges in each $L^s(\pi)$, $s\ge2$. The same geometric sum as in \eqref{sp:potential} gives $\|g\|_{L^s}\le C_{K,\gamma}s$. Now $f=g-Pg$ and hence
\[
 S_n=g(X_0)-g(X_n)+
     \sum_{k<n}\bigl(g(X_{k+1})-Pg(X_k)\bigr).
\]
By stationarity and orthogonality, the squared $L^2$ norm of the martingale sum is $n\,\E(g(X_1)-Pg(X_0))^2$. Along the given sequence its $L^2$ norm stays below $\|S_n\|_{L^2}+2\|g\|_{L^2}$. The coefficient of $n$ must therefore vanish, leaving only the two endpoints. Take $s=p+\log(n+1)$. Then $\|\max_{j\le n}|g(X_j)|\|_{L^p}\le(n+1)^{1/s}\|g\|_{L^s}$. For fixed $\pi f^2>0$ we have $\lambda_F=\log(e+n\pi f^2)=\log n+O_f(1)$, so the maximal moment is $O(p)$ along $p\asymp\lambda_F\to\infty$.
\end{remark}

\subsection{A finite chain attaining the scalar bound}
\label{sec:scalar-product-example}

\begin{proof}[Proof of \cref{thm:scalar-product}\textup{(b)}]
The chain usually moves by at most one, but it can occasionally jump from the top of its state space back to zero. Fix an integer $r\ge3$ and run a chain $Y$ on $\{0,\ldots,r\}$. It moves up with probability $1/16$ and down with probability $1/4$, holding whenever the proposed move leaves the interval. At $r$ we take probability $s=1/8$ from the holding probability and use it for a jump to $0$. Write $P$ for the transition matrix and start the chain in its stationary law $\pi$. Across the cut $\{0,\ldots,i\}$ the stationary flows balance, so $\pi_i/16=\pi_{i+1}/4+s\pi_r$ for $0\le i<r$. Solving this recursion gives
\[
 \pi_i=\pi_r\bigl((5/3)4^{r-i}-2/3\bigr),\qquad
 \pi_i\asymp4^{-i},\qquad \pi_{i+1}\le\pi_i/4 ,
\]
with absolute comparison constants. As $r\to\infty$, these laws
converge in their first two moments to the geometric law
$(\tfrac34\,4^{-i})_{i\ge0}$, whose variance is $4/9$.

We first check that the mixing estimate is uniform in the height of the chain. For a real function $f$ write $\Delta_i=f(i+1)-f(i)$. Telescoping from zero and applying Cauchy--Schwarz gives $(f(i)-f(0))^2\le\sum_{j<i}2^{i-j}\Delta_j^2$. On summing against the stationary law, the coefficient of each squared difference is bounded by $\sum_{i>j}2^{i-j}\pi_i\le\pi_j$. Hence $\operatorname{Var}_\pi f\le\sum_{i<r}\pi_i\Delta_i^2$. To bound the same differences by the one-step loss of variance, keep just the moves that hold or go up. Since $P(i,i)\ge1/2$, stationarity gives
\[
 \|f\|_2^2-\|Pf\|_2^2
 =\sum_i\pi_i\operatorname{Var}_{P(i,\cdot)}f
 \ge \sum_{i<r}\pi_iP(i,i)P(i,i+1)\Delta_i^2
 \ge \tfrac1{32}\operatorname{Var}_\pi f .
\]
Consequently $\|P\|_{L^2_0(\pi)}\le\beta=\sqrt{31/32}$, uniformly
in $r$.

Now observe the edges $X_i=(Y_i,Y_{i+1})$. Their state space consists of the edges of positive stationary probability. Write $Q$ for the edge transition matrix. For a centered edge function $a$ let $\bar a(y)=\sum_zP(y,z)a(y,z)$. This conditional mean is $\pi$-centered and satisfies $\|\bar a\|_2\le\|a\|_2$. Since $Q^h a(x,y)=P^{h-1}\bar a(y)$ for $h\ge1$, we have $\|Q^h\|_{L^2_0}\le\beta^{h-1}$ and $\|Q^{65}\|_{L^2_0}\le(31/32)^{32}<e^{-1}$. Consecutive edges still share one state. In fact, for any nonconstant $\pi$-centered $g$, take $a(x,y)=g(x)$. Then $Qa(x,y)=g(y)$ has the same norm, so $\|Q\|_{L^2_0}=1$.

Write $\nu=s\pi_r$ for the stationary probability of a jump from $r$ to $0$. Let $R_i=\one_{\{Y_i=r,\,Y_{i+1}=0\}}$ indicate such a jump, and let $N_n=\sum_{i<n}R_i$ count them. From the change in height we subtract the size of a jump whenever one occurs. After centering and scaling, the resulting observation is
\[
 F(x,y)=\tfrac12\bigl(x-y-r\one_{\{x=r,\,y=0\}}+r\nu\bigr)
\]
on every edge. The first three terms inside the parentheses sum to $-1$, $0$ or $1$, even on a jump. The centering term satisfies $r\nu\le s$ because $\pi_r=\min_i\pi_i$, giving $|F|\le1$. When we sum along a path the height differences telescope, leaving
\begin{equation}\label{eq:scalar-reset-sum}
 2S_n=Y_0-Y_n-r(N_n-n\nu).
\end{equation}
Choose the horizon $n=n_r=\lfloor1/(r^2\nu)\rfloor$ to keep the variance contribution of the jumps of constant order. The ordinary edge $(0,1)$ has probability $\pi_0/16$ and satisfies $F(0,1)\to-1/2$. Thus $\E F(X_0)^2\asymp1$ and
$\lambda_F=\log(e+n\E F(X_0)^2)=r\log4-2\log r+O(1)$.

To compute $V_n$ we need to know how quickly the chain can return to the top after a jump. For any starting state $x$ and $j\ge0$, the contraction estimate gives
\begin{equation}\label{eq:scalar-reset-mixing}
 |P^j(x,r)-\pi_r|
 \le \pi_x^{-1/2}\|P^j(\one_{\{r\}}-\pi_r)\|_2
 \le \beta^j\sqrt{\pi_r/\pi_x}.
\end{equation}
A jump leaves the chain at zero. Conditioning on that jump gives $\operatorname{Cov}(R_0,R_h)=\nu s(P^{h-1}(0,r)-\pi_r)$ for $h\ge1$. The errors in \eqref{eq:scalar-reset-mixing} are summable in the lag at $x=0$, so
\[
 \operatorname{Var}N_n=n\nu\bigl(1+O(\nu+\sqrt{\pi_r})\bigr),
 \qquad r^2\operatorname{Var}N_n\longrightarrow1 .
\]
We also need the correlations of the jump count with the two endpoint heights. Put $g(y)=y-\E Y_0$, for which $\|g\|_2$ is uniformly bounded. Conditioning at a jump gives
\begin{align*}
 \operatorname{Cov}(Y_0,R_i)
 &=s\langle g,P^i(\one_{\{r\}}-\pi_r)\rangle_\pi
   =O(\beta^i\sqrt{\pi_r}),\\
 \operatorname{Cov}(Y_n,R_i)
 &=\nu(P^{n-i-1}g)(0)=O(\nu\beta^{n-i-1}).
\end{align*}
Summing over the jump times gives $r\operatorname{Cov}(Y_0-Y_n,N_n)\to0$. The endpoints themselves satisfy $|\operatorname{Cov}(Y_0,Y_n)|\le\beta^n\|g\|_2^2$, so $\operatorname{Var}(Y_0-Y_n)\to8/9$. Substitution in \eqref{eq:scalar-reset-sum} gives $V_n\to(8/9+1)/4=17/36$.

For a lower bound on the moment, count jumps only at well-separated times. Take $h=\lceil C_0r\rceil$ with $C_0$ large enough that $\beta^{h-1}\le\pi_r/2$. Since $\pi_x\ge\pi_r$, estimate \eqref{eq:scalar-reset-mixing} bounds the conditional probability of $R_{jh-1}=1$ from below by $\nu/2$, given $Y_0,\ldots,Y_{(j-1)h}$. This lower bound holds after every history. Successive Bernoulli couplings therefore show that the sampled jump count dominates $\operatorname{Bin}(M,\nu/2)$ with $M=\lfloor n/h\rfloor$. We have $M\nu\asymp r^{-3}$. Take $k=\lfloor r/\log r\rfloor$ and keep just the binomial mass at $k$. This gives
\[
 \Prob(N_n\ge k)\ge
 \left(\frac{M\nu}{2k}\right)^k(1-\nu/2)^M\ge e^{-Cr}
\]
for all sufficiently large $r$. The endpoint difference satisfies $|Y_0-Y_n|\le r$, so \eqref{eq:scalar-reset-sum} gives $2|S_n|\ge r(k-1-n\nu)$ on this event. Taking the $r$th root of the probability costs only a constant factor. We obtain $\|S_n\|_{L^r}\ge c r^2/\log r$.
\end{proof}

\section{A trace estimate for the predictable quadratic variation}
\label{sec:trace-input}
The predictable quadratic variation $W$ is random. In the proof under total-variation mixing we will estimate its upper tail separately. Here we bound the probability of a large martingale on the event that $W$ is small. Following the trace-exponential argument of \citet{Tropp2011Freedman,minsker2017some}, we keep track of the trace of the mean bracket.

\begin{lemma}[Trace bound]\label{lem:fnd:trace-phi}
Let $D_1,\ldots,D_N$ be Hermitian martingale differences for $(\cF_k)$ with $\|D_k\|\le R$ almost surely. Put $M=\sum_kD_k$, $W=\sum_k\E[D_k^2\mid\cF_{k-1}]$ and $B=\E W$. For $x\ge1$, $t>0$ and $v>0$ with
\begin{equation}\label{eq:fnd:trace-conditions}
  t\ge8xR,\qquad v\le t^2/(8x),
\end{equation}
one has
\begin{equation}\label{eq:fnd:trace-tail}
 \Pp\{\|M\|>t,\ \|W\|\le v\}
 \le8x\,\frac{\tr B}{v}e^{-3x}.
\end{equation}
The initial sigma-field may be nontrivial.
\end{lemma}
\begin{proof}
Let $M_k,W_k$ be the partial sums defining $M,W$. Choose $U=t/(8x)\ge R$, $\theta=(\log 2)/U$ and $c=(1-\log 2)/U^2$. On the spectrum of each increment the scalar exponential series gives the quadratic bound
$e^{\theta D_k}\preceq I+\theta D_k+cD_k^2$ by functional calculus. The linear term has conditional mean zero. Taking the operator logarithm gives
$\log\E[e^{\theta D_k}\mid\cF_{k-1}]\preceq c\,\E[D_k^2\mid\cF_{k-1}]$.

We can condition one step at a time because $H=\theta M_{k-1}-cW_k$ is already known at time $k-1$. Conditional Lieb concavity gives the first inequality below, and monotonicity of the trace exponential gives the second.
\[
 \E[\tr e^{\theta M_k-cW_k}\mid\cF_{k-1}]
 \le\tr\exp\{H+\log\E[e^{\theta D_k}\mid\cF_{k-1}]\}
 \le\tr e^{\theta M_{k-1}-cW_{k-1}} .
\]
For the conditional concavity step see \citet{Lieb1973} and \citet[Corollary~1.5]{Tropp2011Freedman}.
Iterating gives $\E\tr e^{\theta M-cW}\le d$. Subtract the constant and linear terms of the exponential by taking $\phi(s)=e^s-s-1$. The constant cancels $d$, and the martingale has mean zero, leaving $\E\tr\phi(\theta M-cW)\le c\,\tr B$.

On $\{\lambda_{\max}(M)>t,\ \|W\|\le v\}$, the largest eigenvalue of $\theta M-cW$ exceeds $b=\theta t-cv$. Our choices give $cv\le8(1-\log 2)x<3x$ and $b\ge8(2\log 2-1)x>3x$. Every eigenvalue contributes a nonnegative term to the trace of $\phi$, and the largest contributes at least $3e^b/4$ since $\phi(s)\ge3e^s/4$ for $s\ge3$. Markov's inequality now bounds this one-sided probability by $4x(\tr B/v)e^{-3x}$. Apply the same argument to $-M$ and add the two probabilities to obtain \eqref{eq:fnd:trace-tail}.
\end{proof}

\section{Proof under total-variation mixing}\label{sec:tv-proof}
We start by sampling the martingale every two mixing windows. On this time scale the conditional squares form a sequence of positive fields. To control their sum, we pass from each field to its own conditional variance. The same matrix $T$ bounds the sum of the mean fields at every stage. This gives a remainder $q_TW_L$. We then use that estimate on the conditional squares of the original martingale to get the scale $\max\{g,\sqrt{W_K}\}$.

\begin{lemma}[Consequences of forward mixing]
\label{tv:lem:mixing}
Under \eqref{inh-forward-tv}, the following statements hold.
\begin{enumerate}
\item The backward potentials satisfy
\begin{equation}
 g\le\frac53W_L,\qquad
 \|M_t-M_s\|\le\frac{16}{3}W_L
 \quad(0\le s<t\le n,\ t-s\le2\tau).
 \label{tv:eq:window}
\end{equation}
\item If $A_j$ is a centered bounded Hermitian field at time $j$,
then, for every vector $u$ and $i<j$,
\begin{equation}
 \|P_{i,j}(A_ju)\|_{L^2(\mu_i)}
 \le c_{j-i}\|A_ju\|_{L^2(\mu_j)},\qquad
 c_r=\min\{1,2\cdot2^{-\lfloor r/\tau\rfloor}\}.
 \label{tv:eq:l2-contraction}
\end{equation}
Consequently, for any deterministic fields
$0\preceq H_k\preceq a_kI_d$,
\begin{equation}
 \mathbb E\left(\sum_{k<n}\{H_k(X_k)-\mu_kH_k\}\right)^2
 \preceq6\,\mathrm w_\tau(a)\sum_{k<n}\mu_kH_k.
 \label{tv:eq:positive-covariance}
\end{equation}
\item On any consecutive skeleton with spacing $2\tau$, the transition
kernels contract centered $L^2$ functions by at most $1/2$. For every
centered bounded Hermitian schedule $(f_j)$ on that skeleton, with
transition products $R_{i,j}$,
\begin{equation}
 \max_i\left\|\sum_{j\ge i}R_{i,j}f_j\right\|_\infty
 \le\frac{17}{15}\max_j\|f_j\|_\infty.
 \label{tv:eq:skeleton-resolvent}
\end{equation}
Only transitions between observed skeleton sites are required.
\end{enumerate}
\end{lemma}

\begin{proof}
Since $F_j$ is centered, the mixing bound and uniform-norm contraction give
$\|P_{k,j}F_j\|_\infty
\le\min\{1,2\cdot4^{-\lfloor(j-k)/\tau\rfloor}\}L_j$.
Read the sum for $G_k$ in windows of length $\tau$, starting at $k$.
The first window contributes at most $W_L$. The contributions of later windows form a geometric bound, giving
$g\le(1+2\sum_{b\ge1}4^{-b})W_L=5W_L/3$.
By \eqref{inh-pathwise},
$M_t-M_s=\sum_{k=s}^{t-1}F_k(X_k)+G_t(X_t)-G_s(X_s)$.
An interval of length at most $2\tau$ has envelope sum at most $2W_L$. Adding the two endpoint bounds proves (i).

Now let $f$ be a centered finite-dimensional Hilbert-valued function at time $t$, and write $\varepsilon=4^{-\lfloor(t-s)/\tau\rfloor}$.
We can integrate $f$ against the signed measure $P_{s,t}(x,\cdot)-\mu_t$ by centering. Cauchy--Schwarz with its variation measure gives
\[
 \|P_{s,t}f(x)\|^2
 \le2\varepsilon\int\|f\|^2\,d\{P_{s,t}(x,\cdot)+\mu_t\}.
\]
Integrate with respect to $\mu_s$. Both measures on the right then give the same integral of $\|f\|^2$, so the operator norm between the two $L^2$ spaces is at most $2\sqrt\varepsilon$. Jensen's inequality also bounds it by one. Taking the smaller bound gives \eqref{tv:eq:l2-contraction}.

For \eqref{tv:eq:positive-covariance}, fix $u\in\mathbb C^d$ and write $A_k=H_k-\mu_kH_k$.
The two scalar quantities we need are $b_k=u^*\mu_k(H_k)u$ and $v_k^2=\mu_k\|A_ku\|^2$. They satisfy $v_k^2\le a_kb_k$ because $H_k^2\preceq a_kH_k$. Expand the square, keeping both orders of each cross term, and use \eqref{tv:eq:l2-contraction} on the later field. This gives
\[
 u^*\mathbb E\left(\sum_kA_k(X_k)\right)^2u
 \le\sum_kv_k^2+2\sum_{i<j}c_{j-i}v_iv_j
 \le\sum_kb_k\left(a_k+\sum_{j\ne k}c_{|j-k|}a_j\right).
\]
In the last step we used $2v_iv_j\le a_jb_i+a_ib_j$, also valid for zero coefficients.
To estimate the coefficient of $b_k$, extend $(a_k)$ by zero and group the distances from $k$ into windows of length $\tau$ on either side. Count $k$ on the right. Each side contributes at most
$(1+1+\sum_{m\ge2}2^{1-m})\mathrm w_\tau(a)
=3\mathrm w_\tau(a)$.
The coefficient is at most $6\mathrm w_\tau(a)$ for every $k$. As $u$ was arbitrary, this proves (ii).

One full step on the skeleton gives $2\sqrt{4^{-2}}=1/2$ in (ii). For the uniform estimate, a centered field $r\ge1$ skeleton steps away contributes at most $2\cdot16^{-r}$ times its envelope. Including the field at the current site gives $1+2\sum_{r\ge1}16^{-r}=17/15$ in (iii).
\end{proof}

\begin{lemma}[Positive fields with a fixed covariance reference]
\label{tv:intrinsic-positive}
Let $N\ge1$ and let $Y_0,\ldots,Y_{N-1}$ be a finite Markov chain with actual marginals
$\nu_j$ and transition kernels $R_j$ from time $j$ to $j+1$.
Suppose that every $R_j$ contracts centered $L^2$ functions by at most
$1/2$, and that
\begin{equation}
 \max_i\left\|\sum_{j=i}^{N-1}R_{i,j}f_j\right\|_\infty
 \le2\max_j\|f_j\|_\infty
 \quad\text{whenever }\nu_jf_j=0
 \label{tv:eq:abstract-resolvent}
\end{equation}
for bounded Hermitian schedules. Here $R_{i,i}=I$ and
$R_{i,j}=R_i\cdots R_{j-1}$.
If the deterministic measurable Hermitian fields satisfy
$0\preceq H_j\preceq I_d$ pointwise and
$B_0=\sum_j\nu_jH_j$, then every deterministic nonzero $T\succeq B_0$
satisfies
\begin{equation}
 \mathbb P\left\{\left\|\sum_j(H_j(Y_j)-\nu_jH_j)\right\|
   >C\{\sqrt{\|T\|x}+x\}\right\}
 \le16\frac{\operatorname{tr}T}{\|T\|}e^{-2x},\qquad x\ge1.
 \label{tv:eq:positive-tail}
\end{equation}
If $B_0=0$, the centered sum vanishes almost surely.
\end{lemma}

\begin{proof}
Successive contractions keep the sum of the cross terms under control. In fact,
\begin{equation}
 \mathbb E\left(\sum_j Z_j(Y_j)\right)^2
 \preceq3\sum_j\nu_j(Z_j^2)
 \quad\text{if }\nu_jZ_j=0.
 \label{tv:eq:abstract-covariance}
\end{equation}
To see the factor three, fix $u$ and put $v_j^2=\nu_j\|Z_ju\|^2$.
For $i<j$, contraction bounds the absolute value of each cross term by $2^{-(j-i)}v_iv_j$. Add the two multiplication orders and use $2v_iv_j\le v_i^2+v_j^2$. The total coefficient of each square is at most $1+2\sum_{r\ge1}2^{-r}=3$.

The recursion starts with $H_j^{(0)}=H_j$. The centered field, its backward potential and its total mean at level $\ell$ are
\[
 X_j^{(\ell)}=H_j^{(\ell)}-\nu_jH_j^{(\ell)},\qquad
 U_j^{(\ell)}=\sum_{i=j}^{N-1}R_{j,i}X_i^{(\ell)},\qquad
 B_\ell=\sum_j\nu_jH_j^{(\ell)}.
\]
For $j<N-1$, use the martingale difference of this potential to define the next field by its conditional square, divided by four. More explicitly,
\[
 \begin{split}
 D_{j+1}^{(\ell)}
 &=U_{j+1}^{(\ell)}(Y_{j+1})-R_jU_{j+1}^{(\ell)}(Y_j),\\
 H_j^{(\ell+1)}
 &=\tfrac14\left\{R_j[(U_{j+1}^{(\ell)})^2]
                    -(R_jU_{j+1}^{(\ell)})^2\right\},
 \end{split}
\]
and at the last site put $D_N^{(\ell)}=0$ and $H_{N-1}^{(\ell+1)}=0$.
The factor of four keeps $0\preceq H_j^{(\ell)}\preceq I_d$ at every level. Indeed, centering a field in this interval gives $\|X_j^{(\ell)}\|_\infty\le1$. The resolvent bound \eqref{tv:eq:abstract-resolvent} then gives $\|U_j^{(\ell)}\|_\infty\le2$. Its conditional variance is positive and bounded by the conditional second moment, so after division by four the next field is again bounded above by $I_d$.

Write $Z_\ell=\sum_jX_j^{(\ell)}(Y_j)$ and let $\mathcal L^{(\ell)}$ be the martingale with differences $D_{j+1}^{(\ell)}$ in the natural filtration. Keep it constant after the last site. Telescoping the backward potentials leaves one initial term, orthogonal to the martingale. Hence
\[
 Z_\ell=\mathcal L_N^{(\ell)}+U_0^{(\ell)}(Y_0),\qquad
 4B_{\ell+1}=\mathbb E(\mathcal L_N^{(\ell)})^2
 \preceq\mathbb E Z_\ell^2\preceq3B_\ell.
\]
The last inequality follows from \eqref{tv:eq:abstract-covariance} since
$\nu_j[(X_j^{(\ell)})^2]
=\nu_j[(H_j^{(\ell)})^2]-(\nu_jH_j^{(\ell)})^2
\preceq\nu_jH_j^{(\ell)}$.
In particular, the same $T$ bounds the total mean at the next level. Collecting the bounds gives
\begin{equation}
 \begin{gathered}
 B_{\ell+1}\preceq B_\ell\preceq T,\qquad
 \|D_{j+1}^{(\ell)}\|\le4,\\
 W_\ell:=\sum_{j<N}\mathbb E[(D_{j+1}^{(\ell)})^2
                          \mid Y_0,\ldots,Y_j]
       =4\sum_jH_j^{(\ell+1)}(Y_j).
 \end{gathered}
 \label{tv:eq:hierarchy}
\end{equation}

Put $b=\|T\|$, $r=\operatorname{tr}T/b$. We let the thresholds double at each step. For $x\ge1$ take
\[
 x_\ell=2^\ell x,\qquad
 z_\ell=D2^\ell(\sqrt{bx}+x),\qquad
 t_\ell=z_\ell-2,\qquad v_\ell=4(b+z_{\ell+1}),
\]
where $D\ge512$ is numerical. The trace bound requires $t_\ell\ge8x_\ell\cdot4$ and $v_\ell\le t_\ell^2/(8x_\ell)$. The first follows from $t_\ell\ge z_\ell/2$. For the second, $t_\ell^2/(8x_\ell)$ is at least $D^2 2^\ell(b+2\sqrt{bx}+x)/32$, and $v_\ell\le2^\ell\{4b+8D(\sqrt{bx}+x)\}$.
On the event $\{\|Z_{\ell+1}\|\le z_{\ell+1}\}$ the bracket satisfies $\|W_\ell\|\le v_\ell$ by \eqref{tv:eq:hierarchy}. If $\|Z_\ell\|>z_\ell$, subtracting the bounded initial term leaves $\|\mathcal L_N^{(\ell)}\|>t_\ell$. We can therefore apply Lemma~\ref{lem:fnd:trace-phi} on the first event to get
\[
 \mathbb P\{\|Z_\ell\|>z_\ell\}
 \le\mathbb P\{\|Z_{\ell+1}\|>z_{\ell+1}\}
       +8r x_\ell e^{-3x_\ell},
\]
where $\operatorname{tr}\mathbb EW_\ell/v_\ell
=4\operatorname{tr}B_{\ell+1}/v_\ell\le r$.
The iteration stops after finitely many steps because $\|Z_\ell\|\le N$ at every level, and $z_\ell\to\infty$. Adding the errors up to the first threshold exceeding $N$ gives \eqref{tv:eq:positive-tail}, since
$\sum_{\ell\ge0}2^\ell x e^{-3\cdot2^\ell x}\le2e^{-2x}$.
If $B_0=0$, positivity already gives $H_j(Y_j)=0$ almost surely for every $j$.
\end{proof}

\begin{lemma}[The envelope bound]
\label{tv:lem:envelope}
Under the assumptions of Theorem~\ref{thm:conditional-energy}, let
$B=\mathbb E M_n^2$. For every deterministic nonzero $T\succeq B$,
\begin{equation}
 \left\|\max_{m\le n}\|M_m\|\right\|_{L^p}
 \le C\{\sqrt{q_T\|T\|}+q_TW_L\}.
 \label{tv:eq:envelope-martingale}
\end{equation}
Adding $2g$ bounds the maximal partial sum. In particular, if
$T\succeq V_n$, the partial sum itself satisfies
\begin{equation}
 \left\|\max_{m\le n}\|S_m\|\right\|_{L^p}
 \le C\{\sqrt{q_T\|T\|}+q_TW_L\}.
 \label{tv:eq:envelope-sum}
\end{equation}
\end{lemma}

\begin{proof}
If $W_L=0$, every observation vanishes. Otherwise, sample the innovation martingale at $t_j=\min(2j\tau,n)$ for $0\le j\le J$, where $J=\lceil n/(2\tau)\rceil$. By \eqref{tv:eq:window} the block increments $\Delta_{j+1}=M_{t_{j+1}}-M_{t_j}$ satisfy
$\|\Delta_{j+1}\|\le R:=2W_L+2g\le16W_L/3$.
The Markov property lets us write each conditional square as $\widetilde K_j(Y_j)$, a deterministic function of the starting site $Y_j=X_{2j\tau}$, $0\le j<J$. To define it at any state, start the chain there and integrate the square of the increment over the block. By \eqref{inh-pathwise} the increment is bounded by $R$ on each such path, and the backward recursion makes its conditional mean zero. In particular $0\preceq\widetilde K_j\preceq R^2I_d$. A short last block changes its square field. Consecutive starting sites are always $2\tau$ steps apart. If $J=1$, there is just one starting site.

The bracket is now $\widetilde W=\sum_{j<J}\widetilde K_j(Y_j)$, with mean $\mathbb E\widetilde W=B$. Put $b=\|T\|$, $r=\operatorname{tr}T/b$.
By Lemma~\ref{tv:lem:mixing}(iii), the chain on starting sites meets the assumptions of Lemma~\ref{tv:intrinsic-positive}. Use that lemma on $\widetilde K_j/R^2$, with reference $T/R^2$, to get
\begin{equation}
 \mathbb P\{\|\widetilde W-B\|
       >C_0(R\sqrt{bx}+R^2x)\}
 \le16r e^{-2x},\qquad x\ge1.
 \label{tv:eq:coarse-bracket}
\end{equation}
Take $v=b+C_0(R\sqrt{bx}+R^2x)$ so that $\|\widetilde W\|\le v$ outside the exceptional event in \eqref{tv:eq:coarse-bracket}. The trace ratio satisfies $\operatorname{tr}\mathbb E\widetilde W/v\le r$. With $t=C_1(\sqrt{bx}+Rx)$, a sufficiently large numerical $C_1$ gives $t\ge8xR$ and $v\le t^2/(8x)$. Adding the exceptional probability to the trace bound from Lemma~\ref{lem:fnd:trace-phi} gives
\begin{equation}
 \mathbb P\{\|M_n\|>C_1(\sqrt{bx}+Rx)\}
 \le24r e^{-2x},\qquad x\ge1.
 \label{tv:eq:terminal-tail}
\end{equation}
The trace bound contributes $8rx e^{-3x}\le8r e^{-2x}$ here.
To pass to moments, shift $x$ by $\log(24er)$ and integrate the exponential tail. The square-root term contributes a factor $C\sqrt p$, and the linear term contributes $Cp$. Since $p+\log(24er)\le Cq_T$, this gives
$\|\|M_n\|\|_{L^p}\le C(\sqrt{q_Tb}+q_TR)$.
We now return to the original time indices. The norms of the martingale form a scalar submartingale, so Doob's inequality gives \eqref{tv:eq:envelope-martingale} with a factor $p/(p-1)\le2$. Passing to partial sums adds at most $2g$ from the endpoints. When $T\succeq V_n$, we have $T\succeq B$ and $2g\le10W_L/3$, which gives \eqref{tv:eq:envelope-sum}.
\end{proof}

\begin{proof}[Proof of Theorem~\ref{thm:conditional-energy}]
As a conditional variance, $K_k$ satisfies
$0\preceq K_k\preceq P_{k+1}(G_{k+1}^2)\preceq g^2I_d$.
At the last step $G_n=0$, so $K_{n-1}=0$. Each increment satisfies $\|D_{k+1}\|\le2g$.
Lemma~\ref{tv:lem:mixing}(i) gives $g\le5W_L/3$. Together with $g\le\max\{g,\sqrt{W_K}\}$, this gives $g\le5h/3$.

Consider the zero-variance cases first. If $B=0$, then $\mathbb E\|M_n\|_{\mathrm{HS}}^2=\operatorname{tr}B=0$. Thus $M_m=\mathbb E[M_n\mid\mathcal F_m]=0$ at every time. Only the two endpoints in \eqref{inh-pathwise} remain, giving the bound $2g$. If $V_n=0$, then $S_n=0$ almost surely. Its Doob martingale $\mathbb E[S_n\mid\mathcal F_m]=S_m+G_m(X_m)$ vanishes, which leaves a single endpoint of norm at most $g$. These cases also cover $g=0$ or $W_K=0$. For the rest of the proof take $B\ne0$ and $g,W_K>0$.

We apply the envelope bound once more, this time to the fields that make up the bracket $W=\sum_{k<n}K_k(X_k)$. Its mean is $\mathbb EW=B$. Fix nonzero $T\succeq B$ and put $b=\|T\|$, $r=\operatorname{tr}T/b$. Center each field by writing $A_k=K_k-\mu_kK_k$. Positivity gives $\|A_k\|_\infty\le\kappa_k$, and Lemma~\ref{tv:lem:mixing}(ii) gives
\[
 \mathbb E(W-B)^2\preceq6W_KB\preceq6W_KT.
\]
These centered fields have envelope mass $W_K$ per window. We can therefore use \eqref{tv:eq:envelope-sum} with reference $6W_KT$. Multiplying $T$ by a positive scalar leaves its effective rank at $r$. For every $u\ge2$ we get
\[
 \|\|W-B\|\|_{L^u}
 \le C\{\sqrt{W_Kb\,q_u}+W_Kq_u\},\qquad
 q_u=u\vee\log(er).
\]
In tail form, for $x\ge1$, this reads
\begin{equation}
 \mathbb P\{\|W-B\|>C_0(\sqrt{W_Kbx}+W_Kx)\}
 \le er e^{-2x}.
 \label{tv:eq:fine-bracket}
\end{equation}
Indeed, when $2x\ge\log(er)$ we set $u=2x$ and use Markov's inequality at $e$ times the moment bound. For smaller $x$ the right-hand side already exceeds one.

The increments are bounded by $2g$, and the bracket estimate involves $\sqrt{W_K}$. To cover both scales put $h_0=\max\{g,\sqrt{W_K}\}$. Use $v=b+C_0(\sqrt{W_Kbx}+W_Kx)$ and $t=C_1(\sqrt{bx}+h_0x)$. For a sufficiently large numerical $C_1$, we have $t\ge8x(2g)$ and $v\le t^2/(8x)$. Outside the event in \eqref{tv:eq:fine-bracket} we have $\|W\|\le v$, and $\operatorname{tr}\mathbb EW/v\le r$. Apply Lemma~\ref{lem:fnd:trace-phi} to the martingale at the original times and add the exceptional probability. This gives
\[
 \mathbb P\{\|M_n\|>C_1(\sqrt{bx}+h_0x)\}
 \le Cr e^{-2x},\qquad x\ge1.
\]
Integrate the tail and use the scalar Doob inequality as after
\eqref{tv:eq:terminal-tail}. We obtain
$\|\max_m\|M_m\|\|_{L^p}
\le C(\sqrt{q_Tb}+q_Th_0)$.
This estimate and \eqref{tv:eq:envelope-martingale} use the same $T$ and $q_T$. We may therefore take the smaller remainder, giving the innovation bound with $h=\min\{W_L,h_0\}$. Passing to partial sums adds $2g\le10h/3$. If $T\succeq V_n$, then $T\succeq B$, and $q_T\ge2$ absorbs the two endpoints in \eqref{eq:energy-main}.
\end{proof}

\section{Directional envelopes and finite norming families}
\label{sec:ptrf-geometry}

When the observations lie in a known matrix space, we use
\cref{thm:conditional-energy} in two ways. We can split each matrix
into rows of blocks and keep a separate envelope for each row.
Or we can measure the whole matrix in a few Hilbert seminorms.
We try both on the same family of sign matrices below.

\subsection{Directional envelopes and norming states}
\label{sec:localized-rows}

Let $I_d=Q_0\succeq\cdots\succeq Q_J=0$ be deterministic orthogonal
projections, with $P_j=Q_{j-1}-Q_j$ and $r_j=\operatorname{rank}P_j\ge1$.
For a deterministic $T\succeq V_n$, put
\begin{equation}\label{row:eq:parameters}
 b_j=\|Q_{j-1}TQ_{j-1}\|,\qquad a_j=p\vee\log(2er_j),\qquad
 \ell_{j,k}=\sup_x\|P_jF_k(x)Q_{j-1}\|.
\end{equation}
The rows $P_jF_kQ_{j-1}$ are rectangular. To apply our bound to one
row, take its Hermitian dilation
$\mathcal D(A)=\left(\begin{smallmatrix}0&A\\A^*&0\end{smallmatrix}\right)$.
Write $h_j$ for the scale in \eqref{eq:energy-parameters} computed
with fields $\mathcal D(P_jF_kQ_{j-1})$ and envelopes $\ell_{j,k}$.
This gives $h_j\le\mathrm w_\tau(\ell_j)$.

\begin{proposition}[Directional envelope bound]\label{row:thm:main}
Under the forward total-variation hypothesis \eqref{inh-forward-tv},
for centered bounded Hermitian fields and $p\ge2$,
\begin{equation}\label{row:eq:tv}
 \left\|\max_{m\le n}\|S_m\|\right\|_{L^p}
 \le C\left\{\left(\sum_j a_jb_j\right)^{1/2}
              +\left(\sum_j a_j^2h_j^2\right)^{1/2}\right\}.
\end{equation}
The constant is numerical, and the bound includes $V_n=0$.
\end{proposition}

\begin{proof}
Fix a row and write $Z_j=P_jS_nQ_{j-1}$. After dilation its second
moment is $B_j=\diag(\E Z_jZ_j^*,\E Z_j^*Z_j)$. Since $S_n$ is Hermitian,
\[
 \E Z_jZ_j^*\preceq P_jV_nP_j\preceq b_jP_j,\qquad
 \E Z_j^*Z_j\preceq Q_{j-1}V_nQ_{j-1}\preceq b_jQ_{j-1}.
\]
These inequalities give $\|B_j\|\le b_j$. To bound the effective rank,
observe that the first block has rank at most $r_j$ and that both blocks
have the same trace. For $B_j\ne0$ this gives
$\tr B_j/\|B_j\|\le2r_j$. With $B_j$ as the reference matrix,
\cref{thm:conditional-energy} gives
\begin{equation}\label{row:eq:one-row-tv}
 \left\|\max_{m\le n}\|P_jS_mQ_{j-1}\|\right\|_{L^p}
 \le C\{\sqrt{a_jb_j}+a_jh_j\}.
\end{equation}
For $B_j=0$ the same theorem bounds the left side by the potential
envelope of the dilated row, $g_j\le(5/3)h_j$.

To put the rows back together, write $U=\sum_jP_jXQ_{j-1}$ for the
upper block triangle of a Hermitian matrix $X$, and $D=\sum_jP_jXP_j$
for its block diagonal. Then $X=U+U^*-D$. The rows have orthogonal
ranges, so $U^*U=\sum_j(P_jXQ_{j-1})^*(P_jXQ_{j-1})$ and
$\|X\|\le3(\sum_j\|P_jXQ_{j-1}\|^2)^{1/2}$.
Apply this to each partial sum. After taking the maximum, the triangle
inequality in $L^{p/2}$ and the row estimate \eqref{row:eq:one-row-tv}
give \eqref{row:eq:tv}.
\end{proof}

The row widths can grow quite quickly if the covariances and envelopes
decay. For instance, suppose $r_j\le C_r2^{j-1}$,
$b_j\le B2^{-\alpha(j-1)}$, and
$h_j\le H2^{-\beta(j-1)}$ for $\alpha,\beta>0$. Then
\begin{equation}\label{row:eq:decay-tv}
 \left\|\max_{m\le n}\|S_m\|\right\|_{L^p}
 \le C_{\alpha,\beta,C_r}\{\sqrt{pB}+pH\}.
\end{equation}
To sum the two terms, use $a_j\le C_{C_r}(p+j)$ and
$\sum_{j\ge1}(p+j)^s2^{-\gamma(j-1)}\le C_{s,\gamma}p^s$
for $s=1,2$ and $\gamma>0$.

The other approach only needs to recover the operator norm on
$\mathcal E\subset\Hd$, the deterministic real span of the field values.
For this, choose density matrices $\rho_1,\ldots,\rho_M$ satisfying
\begin{equation}\label{ns:eq:norming}
 \|A\|\le K\max_{i\le M}|A|_i,\qquad
 |A|_i=(\tr(\rho_iA^2))^{1/2},\qquad A\in\mathcal E,
 \qquad \rho_i\succeq0,\quad\tr\rho_i=1.
\end{equation}
Both $K\ge1$ and $M\ge1$ may depend on the span and on $d$.
Each density matrix gives its own variance and envelope. In terms of
the potentials $G_k$ and conditional squares $K_k$ of
\cref{sec:main-results}, these quantities are
\begin{align}
 v_i&=\tr(\rho_iV_n),& L_{i,k}&=\sup_x|F_k(x)|_i,\notag\\
 g_i&=\max_{k\le n}\sup_x|G_k(x)|_i,&
 \kappa_{i,k}&=\sup_x\tr(\rho_iK_k(x)),\notag\\
 h_i&=\min\{\mathrm w_\tau(L_i),
          \max\{g_i,\sqrt{\mathrm w_\tau(\kappa_i)}\}\},&
 v_*&=\max_i v_i,\quad h_* =\max_i h_i.
 \label{ns:eq:energy}
\end{align}

\begin{proposition}[Finite norming families]\label{ns:prop:main}
Under the forward total-variation hypothesis, if \eqref{ns:eq:norming} holds, then for every real $p\ge2$,
\begin{equation}\label{ns:eq:tv}
 \left\|\max_{m\le n}\|S_m\|\right\|_{L^p}
 \le CK\{\sqrt{q_Mv_*}+q_Mh_*\},\qquad q_M=p\vee\log M.
\end{equation}
Here $v_*\le\|V_n\|$ and $h_*\le h$.
\end{proposition}

\begin{proof}
Fix a density matrix. The seminorm it defines is the Hilbert space
norm of $A\rho_i^{1/2}$. Write this vector as $z_i(A)$, using the real
inner product $\operatorname{Re}\tr(A^*B)$ on complex matrices.
We embed the vector in a Hermitian matrix by the real-linear map
\[
 \mathcal A_i(A)=\begin{pmatrix}0&z_i(A)^{\mathsf T}\\z_i(A)&0\end{pmatrix}
 \quad\hbox{satisfies}\quad \|\mathcal A_i(A)\|=|A|_i.
\]
At time $n$ the second moment of this matrix is $\diag(v_i,C_i)$,
where $C_i=\E z_i(S_n)z_i(S_n)^{\mathsf T}\succeq0$ and $\tr C_i=v_i$.
When $v_i>0$, its norm is $v_i$ and its effective rank is $2$.
The same calculation works for an innovation given $X_k=x$. The
upper-left entry of its conditional second moment is
$\tr(\rho_iK_k(x))$. The other block is positive with the same trace,
so the upper-left entry gives the norm. This identifies all the
parameters in \eqref{ns:eq:energy}. For $u\ge2$,
\cref{thm:conditional-energy} gives
\[
 \left\|\max_m|S_m|_i\right\|_{L^u}
 \le C\{\sqrt{uv_i}+uh_i\}.
\]
When $v_i=0$ we can use the zero-variance estimate
$\max_m|S_m|_i\le g_i\le(5/3)h_i$. Now take $u=q_M$.
Taking the maximum over the $M$ seminorms costs a factor of at most
$M^{1/u}\le e$ in $L^u$. The remaining comparisons follow from
$|A|_i\le\|A\|$ and $\tr(\rho_iK_k)\le\|K_k\|$.
\end{proof}

\subsection{Alternating bases with harmonic weights}

\begin{example}[Vector signs with harmonic weights in alternating bases]
\label{row:ex:harmonic}
Let $d,n\ge2$, $D_d=\diag(1,2^{-1/2},\ldots,d^{-1/2})$, and let
$R_d$ rotate each successive coordinate pair through $\pi/4$, fixing
a final unpaired coordinate. Let $X_0,\ldots,X_n$ be independent
uniform vectors in $\{-1,1\}^d$, and put
\[
 \Xi(x)=\diag(x_1,\ldots,x_d),\qquad
 F_k(x)=\begin{cases}D_d\Xi(x),&k\text{ even},\\
 R_dD_d\Xi(x)R_d^*,&k\text{ odd}.\end{cases}
\]
The fields are centered, have envelope one and TV scale $\tau=1$.
The alternating bases give a noncommuting family. Squaring removes the
random signs and leaves
\begin{equation}\label{row:eq:harmonic-squares}
 F_k(x)^2=\begin{cases}D_d^2,&k\text{ even},\\
 R_dD_d^2R_d^*,&k\text{ odd},\end{cases}
 \qquad \tfrac12D_d^2\preceq F_k(x)^2\preceq2D_d^2.
\end{equation}
On each rotation block the two entries of $D_d^2$ differ by a factor
of at most two, which gives the comparison. Write $H_d=\sum_{i=1}^d i^{-1}$
and let $n_0,n_1$ count the even and odd indices below $n$. Independence
eliminates the cross terms in the covariance, leaving
\begin{equation}\label{row:eq:harmonic-covariance}
 V_n=n_0D_d^2+n_1R_dD_d^2R_d^*,\qquad
 \tr V_n=nH_d,\qquad \tfrac n2D_d^2\preceq V_n\preceq2nD_d^2.
\end{equation}
Also $V_n\preceq nI_d$, so its effective rank lies in $[H_d,2H_d]$.

Group the coordinates by size. Let $Q_j$ project onto $i\ge2^j$ and
stop at $Q_J=0$. We have $r_j\le2^{j-1}$, $b_j\le2n2^{-(j-1)}$, and
\[
 \ell_{j,k}\le\|F_kQ_{j-1}\|_\infty
 =\|Q_{j-1}F_k^2Q_{j-1}\|^{1/2}
 \le\sqrt2\,2^{-(j-1)/2}.
\]
This estimate still holds when the projection cuts through a rotation
block. Now $h_j\le\max_k\ell_{j,k}$, so \eqref{row:eq:decay-tv} gives
\begin{equation}\label{row:eq:harmonic-bound}
 \left\|\max_{m\le n}\|S_m\|\right\|_{L^p}
 \le C\{\sqrt{pn}+p\},\qquad p\ge2.
\end{equation}
At fixed $p$ the order $\sqrt n$ is attained already at the last time,
since $\E\|S_n\|^2\ge\|V_n\|\ge n/2$.

How small can we make the bound in \eqref{ns:eq:tv} by choosing the
norming states? Write $u_d=p\vee\log(eH_d)$. We claim that
\begin{equation}\label{row:eq:harmonic-norming-separation}
 \inf_{M,K,(\rho_i)}K\{\sqrt{q_Mv_*}+q_Mh_*\}
 \asymp\sqrt{nu_d}+u_d,\qquad p\ge2,
\end{equation}
where the infimum is over families satisfying \eqref{ns:eq:norming}
on the observation span. Both constants are numerical.

Any norming family must detect each coordinate. Indeed, the sign average
of $x_jF_0(x)$ is $j^{-1/2}E_{jj}$, so every diagonal matrix belongs
to the span. Write $w_{ij}=(\rho_i)_{jj}$. Testing $E_{jj}$ in
\eqref{ns:eq:norming} gives $\max_iw_{ij}\ge K^{-2}$.
Apply the lower covariance bound to the first coordinate. A second
bound comes from summing over all $i,j$. Together they give
\begin{equation}\label{row:eq:harmonic-norming-cost}
 K^2v_*\ge\frac n2\max\{1,H_d/M\}.
\end{equation}
Independence gives $G_k=F_k$ for $k<n$. As $\tau=1$, we have
$g_i=\max_kL_{i,k}$ and $h_i=g_i$, so $v_i\le nh_i^2$.
Put $A:=K\sqrt{v_*/n}\le Kh_*$. With many states, $M\ge\sqrt{H_d}$,
we have $q_M\ge cu_d$ and $A\ge1/\sqrt2$. With fewer states, the
cost comes from $A\ge H_d^{1/4}/\sqrt2\ge c\log(eH_d)$, while $q_M\ge p$.
Either way, $A\sqrt{q_M}\ge c\sqrt{u_d}$ and $Aq_M\ge cu_d$.
This gives both terms in the lower bound for every $n,p$.

For a family that attains this order, keep the rotation blocks intact.
Distribute the $b=\lceil d/2\rceil$ blocks cyclically into
$M=\min\{b,\lceil H_d\rceil\}$ groups, counting the final singleton as a
block when $d$ is odd. For the coordinates $I_i$ of group $i$, write
$r_i=|I_i|$ and $s_i=\sum_{j\in I_i}j^{-1}$. The groups differ by
at most one block, so $r_{\max}/r_{\min}\le4$. In each group the first
block contributes at most two to $s_i$. Each later block $i+tM$,
$t\ge1$, contributes at most $2/(tM)$. This gives $s_i\le2+2H_d/M\le6$.
Use the normalized projections $\rho_i=P_{I_i}/r_i$. Every matrix in
the span preserves the groups. On each group its Hilbert--Schmidt
norm bounds its operator norm, so we may take $K=\sqrt{r_{\max}}$.
The group projections $P_{I_i}$ commute with $R_d$. By
\eqref{row:eq:harmonic-squares}, $v_i=ns_i/r_i$ and $h_i^2=s_i/r_i$.
We now have $K^2v_*\le24n$, $K^2h_*^2\le24$, and $q_M\le Cu_d$, as
needed for the upper bound in \eqref{row:eq:harmonic-norming-separation}.
For fixed $p$ and $n\ge u_d$, even this optimized bound exceeds the
attained scale by a factor of order $\sqrt{u_d}$. That factor grows as
$\sqrt{\log\log d}$ when $d\to\infty$.
\end{example}

\section{Variance and cancellation in refresh chains}
\label{sec:ptrf-models}

A refresh chain keeps its current value until the next fresh draw.
We use this simple rule twice. In the first example the observation
is small on most of the state space, even though its oscillation stays
bounded below. In the second, repeated observations cancel in pairs
when we alternate their signs.

\subsection{Small variance and the dependence parameter}
\label{sec:refresh-comparison}

Start $X_0$ uniformly on $[0,1]$. At each step we keep the current
value with probability $\rho=1-a$, where $a\in(0,1)$. For the fresh
draw at time $k$, use the law $\nu_k$ with density $1+b_k(2x-1)$,
where $b_k\in[-1/2,1/2]$ is deterministic. The transition is
\begin{equation}\label{eq:refresh-changing-law}
 P_{k+1}(x,dy)=\rho\delta_x(dy)+a\nu_{k+1}(dy).
\end{equation}
For example, $b_k=(\sin k)/2$ gives a nonperiodic sequence of refresh
laws. The marginals obey $\mu_{k+1}=\rho\mu_k+a\nu_{k+1}$, so their
densities stay in $[1/2,3/2]$. For $0<\varepsilon\le1/4$, take
\begin{equation}\label{eq:rare-injective-observable}
 f_\varepsilon(x)=\varepsilon x+
           \frac{(x-1+\varepsilon)_+}{\varepsilon},\qquad
 F_k(x)=\{f_\varepsilon(x)-\mu_k f_\varepsilon\}A_k,
\end{equation}
where the deterministic Hermitian matrices $A_k$ satisfy $\|A_k\|\le1$
and need not commute.

\begin{proposition}[Small-variance changing refresh model]
\label{prop:refresh-small-variance}
For $p\ge2$ and $q=p\vee\log(ed)$,
\begin{equation}\label{eq:refresh-variance-bound}
 \left\|\max_{m\le n}\|S_m\|\right\|_{L^p}
 \le C\left\{\sqrt{qn\varepsilon/a}+q/a\right\}.
\end{equation}
Writing $v_i=\operatorname{Var}_{\mu_i}(f_\varepsilon)$, one has
\begin{equation}\label{eq:refresh-exact-covariance}
 V_n=\sum_{i<n}v_iA_i^2+
 \sum_{i<j<n}\rho^{j-i}v_i(A_iA_j+A_jA_i),
 \qquad \|V_n\|\le3n\varepsilon/a.
\end{equation}
For $d=1$, $A_i=1$, this variance is also at least
$cn\varepsilon/a$ whenever $na\ge2$.
\end{proposition}

\begin{proof}
Once a refresh occurs, the starting point no longer affects the law
at time $t$. Separating the paths with no refresh gives, on any state space,
\begin{equation}\label{eq:refresh-propagator}
 P_{s,t}(x,\cdot)-\mu_t=\rho^{t-s}(\delta_x-\mu_s),\qquad
 \sup_x\|P_{s,t}(x,\cdot)-\mu_t\|_{\TV}\le2\rho^{t-s}.
\end{equation}
We may therefore use \eqref{inh-forward-tv} with
$\tau=\max\{1,\lceil\log4/(-\log\rho)\rceil\}\le(1+\log4)/a$.
The oscillation of $f_\varepsilon$ is $1+\varepsilon\le2$. Its second
moment is small because the steep part occupies only the last
$\varepsilon$ of the interval. The density upper bound gives
\[
 v_i\le\mu_i(f_\varepsilon^2)
 \le2\varepsilon^2+
 \frac3{\varepsilon^2}\int_{1-\varepsilon}^1(x-1+\varepsilon)^2\,dx
 \le\tfrac32\varepsilon.
\]
Conditioning on whether a refresh occurs also gives
$\E[f_\varepsilon(X_j)-\mu_jf_\varepsilon\mid X_i]
=\rho^{j-i}(f_\varepsilon(X_i)-\mu_if_\varepsilon)$.
Expanding the square of the sum keeps both orders of each matrix
product, which gives the covariance identity. Its norm is at most
$\sum_i v_i(1+2\sum_{h\ge1}\rho^h)\le3n\varepsilon/a$.
The choice $T=(3n\varepsilon/a)I_d$ in \cref{thm:conditional-energy},
with $h\le2\tau$, gives the moment bound.

For the lower bound in the scalar case, start with the uniform law.
Integration gives $\operatorname{Var}_{\mathrm{Unif}}(f_\varepsilon)
=\varepsilon(1+\varepsilon-\varepsilon^2)/3\ge\varepsilon/3$.
The variance is the minimum squared distance to a constant. The
density lower bound then gives $v_i\ge\varepsilon/6$. All scalar
covariances have the same sign, so
\[
 V_n\ge\frac\varepsilon6\lfloor n/2\rfloor
       \frac{1-\rho^{\lceil n/2\rceil}}a
 \ge\frac{1-e^{-1}}{18}\frac{n\varepsilon}a
 \qquad(na\ge2).
\]
\end{proof}

We can now compare the dependence parameters with the variance in hand.
Take $d=1$, $A_k=1$. If $\mu_{k+1}g=0$, then
\[
 P_{k+1}g=\rho(g-\mu_kg),\qquad
 \|P_{k+1}g\|_{L^2(\mu_k)}^2
 \le\rho^2\mu_k(g^2)\le\rho\mu_{k+1}(g^2).
\]
The centered singular value between successive marginals is thus at
most $\sqrt\rho$. Choose blocks of length $\lceil2/(-\log\rho)\rceil$,
allowing the last one to be shorter. At these checkpoints the budget is
$W\le C/a$. Theorem~\ref{l2q:thm:main} gives
$\|\max_m|S_m|\|_p\le C\sqrt{pn\varepsilon/a}+Cp/a$, the same order
we found from total variation in \eqref{eq:refresh-variance-bound}.

The singular-value estimate also lets us apply
\citet[Theorem~10]{zanetti2026} with
$\lambda=1-\sqrt\rho\asymp a$. The variance proxy there uses the
oscillation, so it stays of order $a^{-1}$ as $\varepsilon$ varies.
Integrating the two one-sided tails gives $\|S_n\|_p\le C\sqrt{pn/a}$.
When $n\varepsilon a\gg p$, the right side of
\eqref{eq:refresh-variance-bound} is smaller than $\sqrt{pn/a}$ by
a factor of order $\sqrt\varepsilon$.
To see how large $\sigma_{k+1}$ can be, test the kernel on
$g(x)=(2x-1)^2-1/3$. Every refresh law and marginal centers $g$ and
gives it the same squared integral. Since $P_{k+1}g=\rho g$, we have
$\rho\le\sigma_{k+1}\le\sqrt\rho$. The uniform averaged-product
parameter therefore has order $a$ once the horizon is at least a
constant multiple of $1/a$.

Could a different metric capture the small variance? For any compatible
bounded metric $d_*$, Kantorovich duality gives
\[
 W_{1,d_*}(P_{k+1}(x,\cdot),P_{k+1}(y,\cdot))=\rho d_*(x,y),
 \qquad
 \operatorname{Lip}_{d_*}(f_\varepsilon)
 \operatorname{diam}_{d_*}([0,1])\ge1+\varepsilon.
\]
Because $f_\varepsilon$ is continuous and strictly increasing, the
pullback metric $d_*(x,y)=|f_\varepsilon(x)-f_\varepsilon(y)|$ gives
equality in the second bound. Even with this choice, the optimized
proxies in \citet[Theorems~7--8]{zanetti2026} stay of order $a^{-1}$ as $\varepsilon\downarrow0$.
Every transition has full support, so the support-diameter proxy in
\citet[Theorem~37]{zanetti2026} has order $a^{-2}$. Its fixed-start
formulation applies after the initial independent draw and reindexing.

The chance of keeping exactly the same state has another consequence.
For a measurable set $B$ of positive measure, the paths with no refresh
give
\[
 \frac{\Pp(X_s\in B,X_t\in B)}{\mu_s(B)\mu_t(B)}
 \ge\frac{\rho^{t-s}}{\mu_t(B)}.
\]
Each marginal has a positive density and no atoms, so we can make
$\mu_t(B)$ arbitrarily small. The pairwise $\psi$ coefficient is therefore infinite at every
positive lag. The scalar observation retains this property, since
$f_\varepsilon$ is injective. For this chain the finite-horizon
dependence parameter of \citet{vanwerdesanders2026} grows on the order
of the horizon, while its TV scale is $O(a^{-1})$.
The matrix Bernstein bound of \citet{bannamerlevedeyoussef2016} also
applies by geometric $\beta$-mixing. It measures covariance by a
normalized supremum over subsets of times. Our bound uses the terminal
covariance, with a $q/a$ remainder independent of the horizon.

\subsection{Nonstationary cross-Gram contrasts}
\label{app:new-section}

For the second example, form a rank-one matrix from two weighted sign
vectors. Fix $m\ge3$ and positive weights $w_i$ summing to one. Let
$\pi$ be uniform on pairs $(\varepsilon,\eta)\in\{-1,1\}^{2m}$. Write
$w_* =\max_iw_i$ and take the Hermitian dilation
\begin{equation}\label{app:new-observable}
 \begin{gathered}
 u=(\sqrt{w_i}\varepsilon_i)_{i=1}^m,\qquad
 v=(\sqrt{w_i}\eta_i)_{i=1}^m,\\
 Y=\begin{pmatrix}0&uv^*\\vu^*&0\end{pmatrix},\qquad
 E_0=\diag(w_1,\ldots,w_m,w_1,\ldots,w_m).
 \end{gathered}
\end{equation}
Both sign vectors have unit norm, so $\|Y\|=1$ and
$Y^2=\diag(uu^*,vv^*)$. Take $a\in(0,1/2]$, $\rho=1-a$, and start
$X_0\sim\pi$. At each refresh we tilt the joint law of two adjacent signs in $\varepsilon$.
\begin{equation}\label{app:new-refresh}
 \begin{gathered}
 P_k=\rho I+a\nu_k,\qquad
 \nu_k(dx)=(1+b_k\varepsilon_{j_k}\varepsilon_{j_k+1})\pi(dx),\\
 b_k=\tfrac12\sin k,\qquad j_k=1+((k-1)\bmod(m-1)).
 \end{gathered}
\end{equation}
Each $\nu_k$ centers $Y$ and has density in $[1/2,3/2]$. The marginals
inherit both properties. A refresh law is the unique invariant law of
its kernel, so $\nu_1\ne\nu_2$ rules out a common invariant law.
Take $F_k=(-1)^kY$ and write $S_l=\sum_{k<l}F_k(X_k)$. At even
times we have a sum of differences of adjacent observations.

\begin{proposition}[Covariance and innovation energy]
\label{app:new-proposition}
The chain satisfies \eqref{inh-forward-tv} with
$\tau\le(1+\log4)/a$. Write $E_k=\mu_k(Y^2)$, $N_k=\nu_k(Y^2)$,
and $\gamma_k=(-1)^k(1-(-\rho)^{n-k})/(1+\rho)$.
For even $n\ge4$,
\begin{equation}\label{app:new-covariance}
 V_n=\gamma_0^2E_0+
     a\sum_{k=0}^{n-2}\gamma_{k+1}^2(\rho E_k+N_{k+1}).
\end{equation}
With
\begin{equation}\label{app:new-alpha}
 \alpha_n=\frac{na}{1+\rho}
          +\frac{2\rho(1-\rho^n)}{(1+\rho)^2},
 \qquad na/2\le\alpha_n\le na,
\end{equation}
one has
\begin{equation}\label{app:new-covariance-comparison}
 \tfrac12\alpha_nE_0\preceq V_n\preceq\tfrac32\alpha_nE_0,
 \qquad\operatorname{diag}V_n=\alpha_nE_0,
 \qquad\tr V_n=2\alpha_n.
\end{equation}
The energy scale in \eqref{eq:energy-parameters} satisfies $h\le C$
uniformly in $a,n,m$ and the weights.
\end{proposition}

\begin{proof}
The same no-refresh calculation \eqref{eq:refresh-propagator} gives
the TV bound. The density bounds applied to $Y^2$ give
$\tfrac12E_0\preceq E_k,N_k\preceq\tfrac32E_0$. These matrices all
have diagonal $E_0$ because the signs disappear on the diagonal.
Also $P_{k+1}Y=\rho Y$, so the backward potentials are $G_k=\gamma_kY$
with $|\gamma_k|\le1$ and $g=1$. For $k\le n-2$, conditioning on whether
the next step is a refresh gives
\begin{equation}\label{app:new-conditional-energy}
 K_k(x)=a\gamma_{k+1}^2\{\rho Y(x)^2+N_{k+1}\},
 \qquad K_{n-1}=0.
\end{equation}
Substitution in the terminal identity \eqref{inh-terminal-variance}
gives \eqref{app:new-covariance}. We can sum the coefficients of
$E_0$, $E_k$ and $N_{k+1}$ explicitly.
\[
 \gamma_0^2+(1-\rho^2)\sum_{l=1}^{n-1}\gamma_l^2
 =n+2\sum_{h=1}^{n-1}(n-h)(-\rho)^h=\alpha_n.
\]
For the first equality, telescope the recursion
$\gamma_k=(-1)^k+\rho\gamma_{k+1}$. The second follows by summing a
geometric series. For even $n$, use $1-\rho^n\le(n/2)(1-\rho^2)$ in
\eqref{app:new-alpha}. The bounds on $E_k$ and $N_k$ now give
\eqref{app:new-covariance-comparison}. To bound the energy, use
$\|N_k\|\le1$ in \eqref{app:new-conditional-energy}. This gives
$\kappa_k\le2a$, $W_K\le2a\tau$, and $h\le\max\{1,\sqrt{2a\tau}\}\le C$.
\end{proof}

For harmonic weights
\begin{equation}\label{app:new-harmonic}
 H_m=\sum_{i=1}^m i^{-1},\qquad w_i=(iH_m)^{-1},
\end{equation}
the covariance is full rank, with
$\alpha_n/H_m\le\|V_n\|\le3\alpha_n/(2H_m)$. Dividing its trace by this
norm puts its effective rank in $[4H_m/3,2H_m]$.
Theorem~\ref{thm:conditional-energy} then gives
\begin{equation}\label{app:new-maximal-bound}
 \left\|\max_{l\le n}\|S_l\|\right\|_{L^p}
 \le C\{\sqrt{q_mna/H_m}+q_m\},\qquad
 q_m=p\vee\log(eH_m),
\end{equation}
for even $n\ge4$. The energy bound $h=O(1)$ accounts for the
linear term here. Using just the observation envelopes would give the
budget $W_L=\min\{n,\tau\}$.

We can see the noncommutativity of the second moments in a single
matrix entry. Let $\mathsf E_{ij}$ be the matrix units in dimension
$2m$, and put $C_j=\sqrt{w_jw_{j+1}}(\mathsf E_{j,j+1}+\mathsf E_{j+1,j})$.
By sign orthogonality, $N_k=E_0+b_kC_{j_k}$. The first two refresh
laws and the first two marginals give
\[
 (N_1N_2-N_2N_1)_{13}=b_1b_2w_2\sqrt{w_1w_3}\ne0,
 \quad
 (E_1E_2-E_2E_1)_{13}=a^2b_1b_2w_2\sqrt{w_1w_3}\ne0.
\]
For the matrices themselves, sign averaging gives
$\E_\pi[\varepsilon_i\eta_jY]
=\sqrt{w_iw_j}(\mathsf E_{i,m+j}+\mathsf E_{m+j,i})$.
Products of these matrices generate all matrix units. The family thus
has no common nontrivial reducing subspace.

How much do the alternating signs cancel? We can compute the
unsigned covariance on the same path. Since $P_{i,j}Y=\rho^{j-i}Y$,
\begin{equation}\label{app:new-unsigned}
 \begin{gathered}
 V_n^+:=\E\Big(\sum_{k<n}Y(X_k)\Big)^2
 =\sum_{i<n}\Big(1+2\sum_{h=1}^{n-1-i}\rho^h\Big)E_i,\\
 \tfrac12\beta_nE_0\preceq V_n^+\preceq\tfrac32\beta_nE_0,
 \qquad \beta_n=\frac{n(1+\rho)}a
                    -\frac{2\rho(1-\rho^n)}{a^2}.
 \end{gathered}
\end{equation}
For $na\ge4$ we have $n/(2a)\le\beta_n\le2n/a$. At even $n$ this
gives $\tfrac{a^2}{12}V_n^+\preceq V_n\preceq6a^2V_n^+$.
Taking absolute values of the signed covariance coefficients would also
give the unsigned covariance, losing the factor of order $a^2$.

A deterministic bound on the realized bracket can also be too large.
Here the bracket is $\mathcal W_n=a\sum_{k=0}^{n-2}\gamma_{k+1}^2
(\rho Y(X_k)^2+N_{k+1})$.
If the chain stays at $x$ without a refresh, the bracket dominates
$a\rho(\sum_{l=1}^{n-1}\gamma_l^2)Y(x)^2$. For even $n$, at least
$n/2$ of these $\gamma_l$ have magnitude at least $1/2$. Such a path
has positive probability. Hence every deterministic $T\succeq\mathcal W_n$
almost surely satisfies $\|T\|\ge na/16$. For harmonic weights the
terminal variance has norm $\|V_n\|\asymp na/H_m$.

\subsection{A matching bound for every horizon}
\label{gram:sec:intervals}

Between refreshes the matrix is constant. We use that fact to get a
bound for every horizon, keeping $Y$, $\pi$ and the weights from
\eqref{app:new-observable}. At time $k=1,\ldots,n-1$, refresh with
deterministic probability $a_k\in[0,1]$. If the indicator is one, take
a fresh mark of law $\nu_k$. Otherwise keep the previous mark. Take the
initial mark, all fresh marks and all Bernoulli indicators mutually
independent. The initial law and each $\nu_k$ center $Y$ and have
density at most $3/2$ relative to $\pi$.

\begin{theorem}[Maximal cross-Gram bound over refresh intervals]
\label{gram:thm:all-horizons}
For deterministic real coefficients $c_0,\ldots,c_{n-1}$, let
$B=\max_{0\le s<t\le n}|\sum_{k=s}^{t-1}c_k|$ and
$\Lambda=\sum_{k=1}^{n-1}a_k$. For $n\ge1$, $p\ge2$,
\begin{equation}\label{gram:eq:all-weights}
 \left\|\max_{l\le n}\left\|\sum_{k<l}c_kY(X_k)\right\|\right\|_{L^p}
 \le CB\{1+\sqrt{\Lambda w_*}+w_*\sqrt{p\Lambda}+pw_*\}.
\end{equation}
For the changing laws \eqref{app:new-refresh}, $a_k=a\in(0,1/2]$,
and $c_k=(-1)^k$, every $n\ge1$ satisfies
\begin{equation}\label{gram:eq:matched}
 c(1+\sqrt{na\,w_*})
 \le\left\|\max_{l\le n}\|S_l\|\right\|_{L^p}
 \le C_p(1+\sqrt{na\,w_*}).
\end{equation}
Here $c>0$ is numerical and $C_p$ depends only on $p$. Harmonic
weights therefore give the maximal order $1+\sqrt{na/H_m}$.
\end{theorem}

\begin{proof}
If $B=0$ all coefficients vanish, so take $B>0$. First reveal the
refresh indicators. Cutting $\{0,\ldots,n-1\}$ at each refresh leaves
$R$ intervals with independent marks. A fresh mark may equal the
preceding one and still starts a new interval. On interval $j$, write
$(u_j,v_j)$ for the weighted sign vectors and $t_j$ for the sum of the
coefficients. Then $|t_j|\le B$. Put
\[
 z_j=\sqrt{|t_j|/B}\,(u_j,\operatorname{sgn}(t_j)v_j),\qquad
 D=E_0^{1/2}.
\]
For now, all expectations and probability norms are conditional on the
indicators. We chose $z_j$ so that the upper-right block of
$z_jz_j^{\mathsf T}$ is $(t_j/B)u_jv_j^{\mathsf T}$. This block has
mean zero.

To bound the sum of these blocks, let $T\subset\mathbb R^{2m}$ be the
real Euclidean unit ball. For $s,t$ in this ball,
\[
 \max_{j\le R}\|\langle z_j,s-t\rangle\|_{\psi_2}
 \le C\|D(s-t)\|_2,\qquad \|D\|^2=w_*,\quad\tr D^2=2,
\]
where $\|U\|_{\psi_2}=\inf\{b>0:\E e^{|U|^2/b^2}\le2\}$.
Under $\pi$ the linear form is a sum of independent signs, and the
sum of the squared coefficients is at most $\|D(s-t)\|_2^2$. Changing
to the mark law multiplies tail probabilities by at most $3/2$.
Equip the ball with $d_D(s,t)=\|D(s-t)\|_2$. For a standard Gaussian
$g$, the Gaussian majorizing-measure theorem gives
$\gamma_2(T,d_D)\le C\E\|Dg\|_2\le C\sqrt2$ (see
\citet[Remark~3.3]{dirksen2015tail}). The sub-Gaussian radius is at
most $C\sqrt{w_*}$, uniformly over the ball. The centered squares
therefore have Bernstein moment parameters of order $w_*$.
We can now apply \citet[Theorem~5.5]{dirksen2015tail} to the independent
processes $\langle z_j,t\rangle^2-\E\langle z_j,t\rangle^2$, allowing
the laws to vary with $j$. Multiply the empirical-average bound by $R$
to get a bound for the sum. Its chaining terms are at most
$C(1+\sqrt{Rw_*})$, and its deviation terms are at most
$Cw_*(\sqrt{pR}+p)$. Take finite nets in the ball and pass to the
limit by continuity. This gives
\begin{equation}\label{gram:eq:conditional-second-moment}
 \left\|\left\|\sum_{j=1}^R
 (z_jz_j^{\mathsf T}-\E z_jz_j^{\mathsf T})\right\|\right\|_{L^p}
 \le C\{1+\sqrt{Rw_*}+w_*\sqrt{pR}+pw_*\}.
\end{equation}
Returning to the original sum, its values at interval endpoints are
the dilations of the rectangular matrix martingale
$\sum_{j\le i}t_ju_jv_j^{\mathsf T}$. At the last endpoint this
martingale is $B$ times the upper-right block in
\eqref{gram:eq:conditional-second-moment}. Doob's inequality for its
norm costs at most $p/(p-1)\le2$. Stopping inside an interval adds a
matrix of norm at most $B$. Dilation preserves the rectangular norm.

It remains to average over the refresh times. The number $R-1$ of
refreshes is a sum of independent Bernoulli variables of total mean
$\Lambda$, so $\E e^{R-1}\le e^{(e-1)\Lambda}$ and
$\Pp\{R>1+(e-1)\Lambda+x\}\le e^{-x}$. This gives
$\|\sqrt R\|_{L^p}\le C\sqrt{1+\Lambda+p}$.
Use this estimate in the conditional bound. Since
$\sqrt{pw_*}\le1+pw_*$ and $w_*\le1$, we get
\eqref{gram:eq:all-weights}. For alternating coefficients, $B=1$ and
$\Lambda=(n-1)a$. Substitution gives the upper bound in
\eqref{gram:eq:matched}.

The first observation gives $\|S_1\|=1$ at every horizon. To see the
other term in the lower bound, take even $n\ge4$ and use
\eqref{app:new-covariance-comparison}, which gives
$\E\|S_n\|^2\ge\|V_n\|\ge na w_*/2$.
For odd $n\ge5$ we can stop one step earlier, at $N=n-1$. The
initial law, transition kernels and coefficients up to this time
are exactly those of the even-horizon calculation. Hence
$\E\|S_N\|^2\ge Na w_*/2\ge na w_*/4$.
For $n\le3$ we have $na w_*\le3/2$, and the first observation
suffices. These lower bounds give \eqref{gram:eq:matched} with
$c=1/3$.
\end{proof}

For fixed $p$ and harmonic weights, the refresh-interval calculation
\eqref{gram:eq:matched} gives the order $1+\sqrt{na/H_m}$.
This removes the factor involving $\log(eH_m)$ in \eqref{app:new-maximal-bound} for this family.\par

\section*{Statements and Declarations}
\addcontentsline{toc}{section}{Statements and Declarations}

\noindent\textbf{Data availability.}
The article is theoretical. All examples are specified explicitly in the text. No empirical datasets were used.

\smallskip\noindent\textbf{Use of generative AI.}
OpenAI Codex and Anthropic Claude were used to develop and check proof arguments, including the bounds under contraction of product kernels, and to draft and edit the manuscript.

\renewcommand{\bibsection}{\section*{\refname}\addcontentsline{toc}{section}{\refname}}
\bibliography{references}

@article{Lieb1973,
  author = {Lieb, Elliott H.},
  title = {Convex trace functions and the {Wigner--Yanase--Dyson} conjecture},
  journal = {Advances in Mathematics},
  volume = {11},
  number = {3},
  pages = {267--288},
  year = {1973},
  doi = {10.1016/0001-8708(73)90011-X},
  url = {https://www.sciencedirect.com/science/article/pii/000187087390011X}
}

@article{Tropp2011Freedman,
  author = {Tropp, Joel A.},
  title = {{Freedman's} inequality for matrix martingales},
  journal = {Electronic Communications in Probability},
  volume = {16},
  pages = {262--270},
  year = {2011},
  doi = {10.1214/ECP.v16-1624}
}

@article{bannamerlevedeyoussef2016,
  author = {Banna, Marwa and Merlev{\`e}de, Florence and Youssef, Pierre},
  title = {{Bernstein}-type inequality for a class of dependent random matrices},
  journal = {Random Matrices: Theory and Applications},
  volume = {5},
  number = {2},
  pages = {1650006},
  year = {2016},
  doi = {10.1142/S2010326316500064},
  url = {https://arxiv.org/abs/1504.05834}
}

@article{dirksen2015tail,
  author = {Dirksen, Sjoerd},
  title = {Tail bounds via generic chaining},
  journal = {Electronic Journal of Probability},
  volume = {20},
  number = {53},
  pages = {1--29},
  year = {2015},
  doi = {10.1214/EJP.v20-3760}
}

@article{durmusmoulinesnaumovsamsonov2023,
  author = {Alain Durmus and Eric Moulines and Alexey Naumov and Sergey Samsonov},
  title = {Probability and Moment Inequalities for Additive Functionals of Geometrically Ergodic {Markov} Chains},
  journal = {Journal of Theoretical Probability},
  volume = {37},
  number = {3},
  pages = {2184--2233},
  year = {2024},
  doi = {10.1007/s10959-024-01315-7},
  url = {https://doi.org/10.1007/s10959-024-01315-7}
}

@article{merlevedepeligrad2013,
 author={Florence Merlev{\`e}de and Magda Peligrad},
 title={Rosenthal-type inequalities for the maximum of partial sums of stationary processes and examples},
 journal={The Annals of Probability},year={2013},volume={41},number={2},pages={914--960},
 doi={10.1214/11-AOP694}
}

@Article{minsker2017some,
  author    = {Minsker, Stanislav},
  title = {On some extensions of {Bernstein's} inequality for self-adjoint operators},
  pages     = {111--119},
  volume    = {127},
  journal   = {Statistics \& Probability Letters},
  publisher = {Elsevier},
  year      = {2017},
  doi = {10.1016/j.spl.2017.03.020}
}

@article{neemanshiward2024,
  author  = {Joe Neeman and Bobby Shi and Rachel Ward},
  title   = {Concentration Inequalities for Sums of {Markov}-Dependent Random
             Matrices},
  journal = {Information and Inference: A Journal of the IMA},
  volume  = {13},
  number  = {4},
  pages   = {iaae032},
  year    = {2024},
  doi     = {10.1093/imaiai/iaae032},
  url     = {https://doi.org/10.1093/imaiai/iaae032}
}

@article{peligrad2012nonhomogeneous,
  author  = {Peligrad, Magda},
  title   = {Central limit theorem for triangular arrays of non-homogeneous
             {Markov} chains},
  journal = {Probability Theory and Related Fields},
  volume  = {154},
  number  = {3--4},
  pages   = {409--428},
  year    = {2012},
  doi     = {10.1007/s00440-011-0371-6}
}

@article{sethuramanvaradhan2005,
  author = {Sethuraman, Sunder and Varadhan, S. R. S.},
  title = {A Martingale Proof of {Dobrushin}'s Theorem for Non-Homogeneous {Markov} Chains},
  journal = {Electronic Journal of Probability},
  volume = {10},
  number = {36},
  pages = {1221--1235},
  year = {2005},
  doi = {10.1214/EJP.v10-283},
  url = {https://doi.org/10.1214/EJP.v10-283}
}

@article{vanwerdesanders2026,
  author  = {{Van Werde}, Alexander and Sanders, Jaron},
  title   = {Sharp Concentration for Sums of Matrices with {Markovian}
             Dependence through Universality},
  journal = {Probability Theory and Related Fields},
  volume  = {195},
  number  = {3--4},
  pages   = {813--869},
  year    = {2026},
  doi     = {10.1007/s00440-026-01482-0},
  url     = {https://doi.org/10.1007/s00440-026-01482-0}
}

@article{sutterbertatomamichel2017,
 author={Sutter, David and Berta, Mario and Tomamichel, Marco},
 title={Multivariate Trace Inequalities},
 journal={Communications in Mathematical Physics},
 volume={352}, number={1}, pages={37--58}, year={2017},
 doi={10.1007/s00220-016-2778-5}
}

@article{adamczak2008,
 author={Adamczak, Rados{\l}aw},
 title={A tail inequality for suprema of unbounded empirical processes with applications to {Markov} chains},
 journal={Electronic Journal of Probability}, volume={13}, number={34},
 pages={1000--1034}, year={2008}, doi={10.1214/EJP.v13-521}
}

@article{johnson1985,
 author={Johnson, William B. and Schechtman, Gideon and Zinn, Joel},
 title={Best constants in moment inequalities for linear combinations of independent and exchangeable random variables},
 journal={The Annals of Probability}, volume={13}, number={1}, pages={234--253},
 year={1985}, doi={10.1214/aop/1176993078}
}

@article{pengxinzhang2026,
  author = {Peng, Yang and Xin, Yuchen and Zhang, Zhihua},
  title = {Matrix Moment and Concentration Inequalities for Martingales and Ergodic {Markov} Chains with Applications in Statistical Learning},
  journal = {arXiv preprint},
  year = {2026},
  archivePrefix = {arXiv},
  eprint = {2508.04327v3}
}

@article{zanetti2026,
  author = {Zanetti, Luca},
  title = {Matrix concentration inequalities for time-inhomogeneous {Markov} chains},
  journal = {arXiv preprint},
  year = {2026},
  archivePrefix = {arXiv},
  eprint = {2605.24445v1}
}

@article{kachaiev2026,
  author = {Kachaiev, Oleksii},
  title = {A short operator proof of {Hoeffding} inequalities for {Markov} chains},
  journal = {arXiv preprint},
  year = {2026},
  archivePrefix = {arXiv},
  eprint = {2609.23098v1}
}
\end{document}